\documentclass{amsart}
\usepackage{extarrows}
\usepackage{tikz-cd}
\usetikzlibrary{matrix}

\newtheorem{theorem}{Theorem}[section]
\newtheorem{theoremA}{Theorem}

\newtheorem*{theorem*}{Theorem}
\newtheorem{lemma}[theorem]{Lemma}
 \newtheorem{corollary}[theorem]{Corollary}
 \newtheorem{proposition}[theorem]{Proposition}
 \newtheorem*{mainthm*}{Main Theorem}

\theoremstyle{definition}
\newtheorem{definition}[theorem]{Definition}
\newtheorem{example}[theorem]{Example}

\theoremstyle{remark}
\newtheorem{remark}[theorem]{Remark}

\newcommand{\Vol}{\operatorname{Vol}}

\newcommand{\CA}{\mathcal{A}}

\newcommand{\erre}{\mathbb{R}}
\newcommand{\ene}{\mathbb{N}}
\newcommand{\ese}{\mathbb{S}}

\newcommand{\Sup}{\operatorname{Sup}}
\newcommand{\Inf}{\operatorname{Inf}}
\def\kan{I\!\!K^n(b)}

\def\Han{\mathbb{H}^n(b)}

\def\c{{\bf c}}
\def\k{{\bf k}}
\def\s{{\bf s}}

\newcommand{\R}{\mathbb{R}}

\newcommand{\I}{\mathbb{I}}

\begin{document}

\title[Talenti-type theorem]{Isoperimetry and Talenti-type theorems for Poisson equation in complete and non-compact Riemannian manifolds}



\author{Vicent Gimeno i Garcia}
\address{Department of Mathematics, Universitat Jaume I-IMAC,   E-12071, 
Castell\'{o}, Spain}
\curraddr{}
\email{gimenov@uji.es}
\author{Vicente Palmer}
\address{Department of Mathematics, Universitat Jaume I-INIT,   E-12071, 
Castell\'{o}, Spain}
\email{palmer@mat.uji.es}

\thanks{Work partially supported by  AICO grant AICO/2021/252 of Generalitat Valenciana and by the Research Program of University Jaume I Project GACUJIMB/2025/11}



\maketitle

\begin{abstract}

Talenti-type comparison theorems for the Poisson equation on a Riemannian manifold $(M, g)$ are closely linked to the validity of isoperimetric inequalities on it, (see the papers \cite{Mc} and \cite{DH} for the case of complete manifolds, the paper \cite{CLD} for closed manifolds with Ricci curvature bounded from below and \cite{MV} for the more general setting of $RCD(K,N)$ spaces, which includes the closed manifolds with Ricci curvature bounded from below).

Little is known, beyond what McDonald established in \cite{Mc}, about this comparison in spaces of negative curvature. In this article, we present the proof of a series of Talenti-type comparisons for complete and non compact Riemannian manifolds with positive isoperimetric constant, or such that its isoperimetric profile is measurable and bounded from below.  These hypotheses constitutes a unifying frame which  includes, in the non compact case, the settings studied in \cite{Mc}, and \cite{DH}, and moreover includes too the Cartan-Hadamard manifolds.
\end{abstract}

\enlargethispage{5\baselineskip} 
\tableofcontents
\section{Introduction}\label{sec:intro}\

Let $(M^n,g)$ be a complete, non-compact Riemannian manifold of dimension $n\geq 2$. Given an open and precompact domain $D \subseteq M$ with smooth, ($C^\infty$), boundary $\partial D$, we consider the classical Poisson problem with homogeneous Dirichlet boundary condition:

\begin{equation}\label{poisson4}
	\begin{split}
		\Delta^M u+f & =0,\,\text{ on }D,\\
		u\lvert_{\partial D} & = 0,
	\end{split}
\end{equation}

\noindent where $f: D\rightarrow \mathbb{R}$ is a nonnegative function. We shall call this problem the Poisson problem \eqref{poisson4}. 

A central question in geometric analysis is understanding how the geometry of the underlying manifold $(M,g)$ controls the behavior of the solution $u_D$ to the Poisson problem \eqref{poisson4}, a function whose regularity, on the other hand, is  largely determined by the regularity of the given $f$ and its properties.

This description can be achieved via Schwarz symmetrization, which transfer the problem onto a simpler, rotationally symmetric model space $M^n_\omega$ centered at a pole $o \in M_\omega$, constructing a parallel symmetrized Poisson problem on a geodesic ball $B^{\omega,n}_{s(D)} \subseteq M_\omega$ whose volume matches exactly that of the original domain, $\text{Vol}(D) = \text{Vol}(B^{\omega,n}_{s(D)})$:

\begin{equation}\label{poisson5}
	\begin{split}
		\Delta^{M_\omega} v+f^* & =0,\,\text{ on }B^{\omega,n}_{s(D)},\\
		v\lvert_{S^{\omega,n-1}_{s(D)}} & = 0,
	\end{split}
\end{equation}

\noindent where $f^*: B^{\omega,n}_{s(D)} \rightarrow \mathbb{R}_+$ represents the classical Schwarz rearrangement of the data function $f$. The Talenti's comparison establishes a pointwise comparison between the rearranged solution $u^*_D$ and the model solution $v^w_{s_{w}(D)}$, asserting that 
$$u_D^{*_{w}} \leq v^w_{s(D)}$$
\noindent  throughout the symmetrized domain $D^*=B^{\omega}_{s(D)}$. We shall omit, from now on, the subscript $s(D)$, to lighten the notation. Thence, we shall denote as $v^w$ the solution of the symmetrized problem \eqref{poisson5}.
	
	 This  solution $v^{w}$ is a radial function, and it is straightforward to check that it can be expressed in terms of the Green operator in the model space $M_\omega$, $G^w$, as
	 $$v^{w}=G^w(f^*)(r)=\int_r^{s(D)} \frac{\int_0^t f^*(s) w^{n-1}(s)ds}{w^{n-1}(t)}dt$$
	 \noindent so we have  that, as the Green operator in $M$ provides us the solution of the problem (\ref{poisson4}), namely $u_D= G^M(f)$, the Talenti-type inequality can be expressed using the Green operators in $M$ and in $M_w$  in the following way:
	 $$G^M(f)^{*_w}\leq G^w(f^{*_w})$$
	 
	 Concerning the regularity of the solution $u_D$, we can remark that if we assume that $f \in L^2(D)$, then the solution $u_D$ of \eqref{poisson4} belongs to the Sobolev space $u_D \in W^{2,2}(D) \subseteq W^{1,1}(D)$. If, moreover, we assume that $f>0$ a.e. in $D$, then, by Stampacchia's lemma,  the set of critical ponts of $u_D$  have  zero measure, and it can be applied the co-area formula for Sobolev functions on the level sets of $u_D$. We shall assume, along the paper, that $f \in L^2(D)$ and that $f > 0\,\,\text{a.e. in}\,\, D$. Let $T := \sup_D u_D \in (0, \infty]$. Note that the solution $u_D$ may not be bounded, so $T$ can be infinite. In this setting, all measure-theoretic properties on level sets and rearrangements are understood locally on the interval $[0, T)$.
	 

The validity of Talenti-type inequalities is closely linked to underlying isoperimetric inequalities. For instance, inspired by the classical results of G. Talenti in  \cite{Ta1} and G. P\'olya and G. Szeg\"{o} in \cite{PS}, (see too \cite{Ba}), P. McDonald showed in \cite{Mc} that Talenti's inequality
$$u^{*_{w_{0}}}_D \leq v^{w_{0}}_{s(D)}$$
\noindent  holds on any manifold satisfying the classical Euclidean isoperimetric inequality.

This framework was extended to space forms in the same paper \cite{Mc} (see Lemma 3.1 and Theorem 3.1). Specifically, the comparison

$$u^{*_{w_{b}}}_D \leq v^{w_{b}}_{s(D)}$$

\noindent can be obtained by using the space form $M_{\omega_{b}}$ of constant sectional curvature $b$ ($M_{\omega_{b}}=\Han, \,\erre^n \,\,\text{or}\,\,\ese^n(b)$) as the symmetrization model. This estimate holds provided that the ambient manifold $M$ satisfies a \emph{space-form isoperimetric condition}: every domain in $M$ must have a boundary measure at least as large as the corresponding boundary measure of a geodesic ball with the same volume in $M_{\omega_{b}}$.



More precisely, 

\begin{definition}\label{isopcond}
 Let (M,g) be a complete Riemannian manifold. We say that $M$ satisfies an {\em isoperimetric condition with comparison space form $M_{\omega_{b}}$ with constant sectional curvature $b$} iff for all precompact and open  $D\subseteq M$, if $\Vol(D)=\Vol(B^{\omega_{b},n}_{s(D)})$ for some $s(D)$, then $\Vol(\partial D) \geq \Vol(S^{\omega_{b},n-1}_{s(D)})$.
\end{definition}

\begin{remark}\label{remark1}
Notice that the space forms $M_{\omega_{b}}=\Han, \,\erre^n \,\,\text{or}\,\,\ese^n(b)$ themselves satisfy the above condition, with $M_{\omega_{b}}$ serving as the comparison model.
\end{remark}
	
	The Talenti-type result obtained in this context is following:
	
	\begin{theoremA}[see \cite{Mc}]\label{mcresult}
Let (M,g) be a complete Riemannian manifold, satisfying an isoperimetric condition with comparison space form with constant sectional curvature $b$, $\mathbb{K}^{n}(b)$, where $\mathbb{K}^{n}(b)=\Han, \erre^n \,\text{or}\,\,\,\ese^n(b)$.  Let us consider $u^{*_{w_{b}}}_D$ the symmetrization in $M_{\omega_{b}}$ of the solution $u_D$ of the Poisson problem \eqref{poisson4}, with positive $f \in Lip(D)$, and $v^{w_{b}}_{s(D)}$ the solution of the corresponding symmetrized Poisson's problem \eqref{poisson5} posed in the space form $M^n_{w_{b}}$.Then
$$u^{*_{w_{b}}}_D \leq v^{\omega_{b}}_{s(D)}$$
\end{theoremA}

\begin{remark}
Using Remark \ref{remark1} and Theorem \ref{mcresult} we can conclude a Talenti-type inequality in the negatively curved Hyperbolic spaces $\Han$.
\end{remark}
		
	Another geometric context determined by specific bounds for the curvatures and where a Talenti-type inequality holds is given by  the following result:
	
	\begin{theoremA}[\cite{DH}]\label{dhresult}
Let $(M^n,g)$ be a complete Riemannian manifold, such that $Ricc_M \geq 0$ and $\theta:=\lim_{r \to \infty} \frac{\Vol(B^M_r)}{\Vol(B^{\omega_{0},n}_r)} >0$. Let us consider $u^{*_{w_{0}}}_D$ the symmetrized solution in $M_{\omega_{0}}=\erre^n$ of the Poisson problem \eqref{poisson4}, with positive $f \in L^2(D)$, and $v^{w_{0}}_{s(D)}$ the solution of the corresponding symmetrized Poisson's problem \eqref{poisson5} posed in the model space $M^n_{w_{0}}=\erre^n$.
	
	Then, \begin{equation}\label{eqcortalch31}
	u^{*_{w_{0}}}_D \leq \frac{1}{\theta^{\frac{2}{n}}} v^{\omega_{0}}_{s(D)}(r)	
		\end{equation}
		
		Equality in inequality (\ref{eqcortalch31}) for some domain $D\subseteq M$ implies that $\theta=1$, $M \equiv \erre^n$ and  $D\equiv B^{\omega_{0},n}_{s(D)}$
		\end{theoremA}

We remark that in \cite{DH} the authors symmetrize the domain $D$ into a Euclidean ball of volume $\frac{\Vol(D)}{\theta}$, so Talenti's bound is not affected by the factor $\frac{1}{\theta^{\frac{2}{n}}}$. We prefer the equivalent formulation stated above to maintain consistency across the various Talenti comparisons throughout the paper. The proof  of this result is based again, (as in previous Theorem \ref{mcresult}), in an isoperimetric inequality satisfied by the open and precompact domains in these manifolds. In this particular case, the  isoperimetric inequality satisfied by the open precompact domains $D$ in complete Riemannian manifolds with non-negative Ricci curvature and positive asymptotic volume ratio, proved by S. Brendle in \cite{Bre}. 

In recent years, several articles in the literature have studied Talenti-type inequalities on Riemannian manifolds in various settings: parabolic equations on manifolds with nonnegative Ricci curvature (see \cite{ChMW1}), and elliptic equations with Robin or mixed boundary conditions, also on manifolds with nonnegative Ricci curvature (see \cite{ChLW} and \cite{ChMW2}, respectively). Theorems A and B (see \cite{Mc} and \cite{DH} respectively) address Talenti-type inequalities for the Poisson equation with Dirichlet boundary conditions in the setting of complete, non-compact manifolds, which is precisely the context of this paper. The compact case has been addressed in papers \cite{ChMW1}, \cite{CLD} and \cite{MV} (in the latest article, in the more general context of $RCD(K,N)$-spaces, of which closed Riemannian manifolds with positive Ricci curvature are a particular case).


	
	Beyond the results established by McDonald in \cite{Mc}, little is known about Talenti's comparison in complete and non-compact manifolds of negative curvature, where, (when the dimension is bigger than 4), no sharp isoperimetric inequality is available. In this paper, we prove a series of general Talenti-type comparisons for complete, non-compact Riemannian manifolds with controlled and lower semicontinuous isoperimetric profile in Theorem \ref{MainTheorem}, Theorem \ref{TeoConstant}, and Theorem \ref{talenti2}. This control of the isoperimetric profile provides a general frame which includes, in the non-compact case, the settings studied in \cite{Mc} and \cite{DH}, (see Theorem \ref{talenti3}), and furthermore encompass Cartan-Hadamard manifolds, (see Theorem \ref{corTalHad} and Theorem \ref{talenti4}).
	
	The techniques used to prove these results follow the classical approach which can be found in the literature, as e.g., in  \cite{Ta1}, \cite{Mc}, \cite{CLD} and \cite{MV}. This framework relies, in our case, on the generalization of a result of Faber and Krahn which we can find in Lemma 3.1 in \cite{Mc}. A version of this result, in which the isoperimetric profile of the manifold appears naturally, is our Lemma \ref{mac2}. We remark here that the use of the isoperimetric profile to obtain a Talenti-type comparison can be already  found, using a different approach, in the previous paper \cite{MV}.
	
The procedure follows, in the proof of Theorem \ref{MainTheorem}, on applying the divergence theorem and the co-area formula to estimate the relationship between the volumes of the level sets of the solution to the Poisson equation $u_D$ and their boundaries- a link that is indirectly encoded through the estimation of the derivative of its Schwarz symmetrization, and subsequently transferred to the model configuration. 

A key point in our technique is what we have defined as the {\em rearranged radius function}, (see definition \ref{defR}). We have analyzed carefully the regularity of this function, showing in Theorem \ref{abscont} that the rearranged radius is absolutely continuous, which has allowed us to apply directly the fundamental theorem of calculus to get a Talenti type estimation from a comparison between the derivatives of the symmetrized solution $u_D$  and those of the solution to the symmetrized problem, incorporating the isoperimetric profile of the manifold and its relationship with isoperimetric constants into the calibration process. 
    
    Although the statement of Talenti's inequality in our Theorem \ref{MainTheorem} is equivalent to the volume-variable formulation established by Mondino and Vedovato in \cite{MV}, our proof offers a different  approach: while in \cite{MV} are combined techniques of non-smooth metric measure analysis, together the Levy-Gromov isoperimetric inequality, using as a model for the Schwarz symmetrization an one-dimensional space, we follow, as we mentioned previously, the generalization stablised by McDonald in Lemma 3.1 in \cite{Mc} of an estimation of the derivative of the rearranged radius function due to Faber and Krahn, where the model for the symmetrization is given by a rotationally symmetric space. 
   As a consequence, while, when restricted to the Riemannian case, \cite{MV}  operates under positive curvature bounds ($K > 0$), our geometric setup naturally encompasses complete non-compact manifolds with negative curvature (such as Cartan-Hadamard manifolds). Thus, although the core analytical principle is not entirely novel, (since it has already been explored in \cite{MV}), our method provides an accessible framework tailored to curved non-compact geometries.

As we have mentioned above, this framework unifies the settings of the McDonald and Chen-Li papers, \cite{Mc} and \cite{DH}, and extends the Talenti-type comparisons to general Cartan-Hadamard manifolds. Moreover, this unified approach preserves sharp Euclidean behavior at small scales while capturing proper hyperbolic characteristics at large scales, (see subsection \ref{hypmodel}). As a result, it yields as a first direct application, Faber-Krahn type inequalities for domains in complete and non-compact manifolds stated in a new and wider context, (see Theorem \ref{eigencompth1} and their  Corollary \ref{fbk1}), recovering the results in \cite{DH}, (see Corollary \ref{eigencor2}). In second place, we have obtained precise updates to the  $L^1$ moments spectrum.

To conclude this introduction, we should add that while embedding Talenti's comparison within a wider context via the isoperimetric profile and its relation with the  isoperimetric constants has complicated the characterization of the equality case, it yields a significant foundational insight. Ultimately, this interplay between Talenti-type comparisons and the isoperimetric profile highlights the deep-seated connection between such analytical results and the classical isoperimetric inequality, leading to the (already known, on the other hand) conclusion that the most elegant and sharpest bounds are naturally reserved for manifolds where this fundamental geometric relationship is optimally realized.
	
\subsection{Outline}\

The paper is structured as follows. Section 2 establishes the geometric preliminaries describing the rotationally symmetric model spaces and introduces the functional properties of the Schwarz rearrangement. Section 3 details the core of our approach: the proof of Theorem \ref{MainTheorem}. Section 4 explores sharp applications of this main theorem in order to obtain Talenti's comparisons across several geometric contexts. Finally, Section 5 is devoted to the study of several applications of the Talenti-type inequalities described in Section 4. In particular, it focuses on obtaining Faber-Krahn inequalities, and bounds for the $L^1$ moments spectrum.

\subsection{Use of AI}
The mathematical ideas, results, and proofs presented in this paper were conceived and developed by the authors. Claude and a free version of Google Gemini were used solely for language editing and bibliographic search. The authors assume full responsibility for the mathematical accuracy and content of the paper.




\section{Preliminaries}\

\subsection{Model spaces}\label{subsec:models}\

In this section we introduce the Riemannian manifolds which will be used as a model to stablish our inequalities.  The reader is referred to \cite[Sect.~3]{Gri}, \cite[p.~29]{GreW} and \cite[Ch.~7]{O'N} for further details.

\begin{definition}\label{model}

We say that a Riemannian manifold $(M,g)$ is a \emph{model space} with center $o \in M$ and radius $R \in (0, \infty)$ if and only if  the Riemannian metric $g$ in $M\setminus\{o\}$ is rotationally symmetric, i.e., its expression with respect to its polar coordinates $(t,\theta)\in  (0,R)\times \ese^{n-1} $ in $M\setminus\{o\}$ is $dt^2+w(t)^2\,d\theta^2$, where $w: (0,R) \to \erre_+$ is a smooth positive function  and $d\theta$ is the standard metric in the unit sphere $\ese^{n-1}$. This implies in particular that $M\setminus\{o\}$ is isometric to the warped product $M^n_w=(0,R)\times_w\,\ese^{n-1}$. The metric $dt^2+w(t)^2\,d\theta^2$ extends smoothly to $o$ if and only if the \emph{warping function} $w$ extends to $0$ in such a way that $w(0)=0$, $w'(0)=1$ and $w^{(k)}(0)=0$ for any even derivation order $k$. The point $o \in M$ is called the {\em center} of the model space.
\end{definition}

As examples of this kind of spaces, we have the real space forms with constant sectional curvature, namely:

\begin{example}[The simply connected space forms]\
The simply connected space forms $\mathbb{K}^{n}(b),\, \big(\Han, \erre^n, \ese^n(b)\big)$ of constant
curvature $b$ are $w_b-$models with warping functions
\begin{equation*}
w_b(r) = \begin{cases} \frac{1}{\sqrt{b}}\sin(\sqrt{b}\, r),\forall r \in (0, \pi/\sqrt{b})\,  &\text{if $b>0$}\\
\phantom{\frac{1}{\sqrt{b}}} r ,\forall r \in (0, \infty)\, &\text{if $b=0$}\\
\frac{1}{\sqrt{-b}}\sinh(\sqrt{-b}\,r),\, \forall r \in (0, \infty)\, &\text{if $b<0$}\quad
\end{cases}
\end{equation*}
Note that for $b > 0$ the function $w_{b}(r)$ admits a smooth
extension to $r = \pi/\sqrt{b}$. 

Note too that in the simply connected space forms $\mathbb{K}^{n}(b)$ with $b \leq 0$, we can consider any point $o \in \kan$ as the pole where the exponential map $\exp_o:T_o\kan\to \kan$ is a diffeomorphism. 

\end{example}

In the model spaces $M^n_w$ we denote by $r:M^n_w\to\erre$ the \emph{distance function} with respect to the center $o_w \in M^n_w$. We have that  $r\in C^\infty(M_w\setminus\{o_w\})$ and $|\nabla r|=1$. Let $B^{w,n}_t(o):=r^{-1}([0,t))$ and $S^{w,n-1}_t(o):=r^{-1}(t)$ be the open metric ball and the metric sphere of radius $t>0$ centered at $o$. Note that $S^{w,n-1}_t$ is always a smooth compact connected hypersurface, and that $-\nabla r$ is the unit normal along $S^{w,n-1}_t$ pointing into $B^{w,n}_t$. From now on, we shall omit the dimension $n$ in the notation $B^{w,n}_t(o)$ and $S^{w,n-1}_t(o)$, writing $B^{w}_t(o)$ and $S^{w}_t(o)$ or even $B^{w}_t$ and $S^{w}_t$ when there is not confusion about the center $o$.

The volume growth in these spaces is controlled by means the following isoperimetric quotient function:
$$
\,q_{w}(r) \, = \, \Vol(B^{w}_{r})/\Vol(S^{w}_{r}) =\, \frac{\int_{0}^{r}
\,w^{n-1}(t)\,dt} {w^{n-1}(r)}\quad 
$$
\noindent which is non-decreasing when $w=w_b$ and  $b \leq 0$, (see \cite{HuMP1}).

\medskip

\subsection{Poisson equation in model spaces. The Green operator}\label{subsec:green}\

We are going to start this subsection with the definition of the Green operator in model spaces. 

\begin{definition}
Let  $(M_w,g_w)$ be a model space and let $B^w_R(o_w) \subseteq M_w$ be a geodesic $r$-ball centered at the center $o_w$ of the model space. Then, given  $u: B^w_R \rightarrow \erre$ a radial function, the Green operator acting on $u$ is defined as the radial function
	$$G(u)(r):= \int_r^R \frac{\int_0^t w^{n-1}(s)u(s)ds}{w^{n-1}(t)}dt$$
\end{definition}

Now, given $\bar f: B^w_R(o_w)\rightarrow \erre$ a nonnegative radial function such that $\bar f \in L^2(B^w_R(o_w))$ let us consider the following  Poisson problem in $M_w$:

\begin{equation}\label{poisson5'}
		\begin{split}
			\Delta^{M_w} v+\bar f & =0,\,\text{ on }B^{w}_{R},\\
			v\lvert_{S^{w}_{R}} & = 0 \, .
		\end{split}
	\end{equation}

We have the following result:

\begin{proposition}\label{greensolution}
The solution $v^w_R:B^w_R(o_w)\rightarrow \erre$ of the Poisson problem (\ref{poisson5'}) is given by
$$v^w_R(r)=G(\bar f)(r)\,\,\forall r \in [0,R]$$
\end{proposition}
\begin{proof}
Solve the ODE
$$v''(r)+(n-1)\frac{w'(r)}{w(r)}v'(r)= -\bar f(r)$$
\noindent with initial condition $v(R)=0$
\end{proof}

\subsection{Symmetrization into Model Spaces}\label{subsec:Symm}\

\medskip

We use the concept of \emph{Schwarz-symmetrization} as considered in e.g., \cite{Ba}, \cite{Po}, or, more recently, in \cite{Mc} and \cite{Cha2}.  This symmetrization it is also known in the literature as the \emph{symmetric decreasing rearrangement}, (see e.g. the works \cite{Bae}, \cite{Bae2}, \cite{Ta1} and \cite{Ta2}). We also refer, for some details in the context of Riemannian manifolds, to the work \cite{PaSa}.

\begin{definition}\label{def:Symm}
	Let $(M^n, g)$ be a complete Riemannian manifold. Suppose that $D \subseteq M$ is a precompact open connected domain in $M^n$. Let $(M_\omega, g_\omega)$ be a rotationally symmetric model space, with center $o_\omega \in M_\omega$. Then the \emph{$\omega$-model space symmetrization of \, $D$} is denoted by $D^{*_{\omega}}$ and is defined to be the unique $s_{\omega}(D)$-ball in $M_\omega$, centered at $o_\omega$
	$$D^{*_{\omega}}:=B^\omega_{s_{\omega}(D)}(o_\omega)$$
	\noindent satisfying

	\begin{equation*}
		\Vol(D)=\Vol\left(B^\omega_{s_{\omega}(D)}(o_\omega)\right).
	\end{equation*}
	\end{definition}
	\begin{remark}
	\begin{enumerate}\
	
	\item We remark that the $\omega$-model space symmetrization of $D \subseteq M$ is only possible when $\Vol(D) \le \Vol(M_w)$.
	
	\item When it is clear from the context, we write  $D^{*}$  instead of $D^{*_{\omega}}$ and $s(D)$ instead of $s_{\omega}(D)$. On the other hand, when we write $D^{*_{\omega}}=B^\omega_{s(D)}(o_\omega)$, it should be clear that the radius of the symmetrization ball is $s(D)=s_{\omega}(D)$ and hence, it shall be omitted in order to lighten the notation occasionally. 
		
	\item In the remainder of the paper, and if there is not confusion, we shall omit the centers $o \in M$ and  $o_\omega \in M^n_\omega$ when we refer to the balls $B_{r}^M(o)$ and $B_{r}^\omega(o_\omega)$ and the spheres $S_{r}^M(o)$ and $S_{r}^\omega(o_\omega)$.
	\end{enumerate}
	\end{remark}

\medskip

Given  $h: D \rightarrow \erre^+$ a  non-negative function on $D$, we are going to introduce the notion of  {\em $\omega$- symmetrization} $h^{*_{\omega}}: D^{*_{\omega}}\rightarrow \erre^+$. To this end, we define

\begin{definition}\label{def:simfuncprevi}
	Let $(M^n, g)$ be a complete Riemannian manifold, $D \subseteq M$ a precompact domain in $M$ and $h:D\subseteq M\longrightarrow\R^+$ a  non-negative function on $D$. For $t\geq 0$ we define the (precompact) level sets
	\begin{equation*}
		D(t):=\left\{x\in D\,|\,h(x) > t\right\}\subseteq M \,\,\,\forall t \in [0,T)
	\end{equation*}
	\noindent where $T:= \sup_{x \in D} h(x)$
	\noindent and
	\begin{equation*}
		\Gamma(t):=\left\{x\in D\,|\,h(x)=t\right\}=\partial D(t).
	\end{equation*}
\end{definition}



Now, we define the {\em symmetrization} of a function:

\begin{definition}\label{def:simfunc}
	Let $(M^n, g)$ be a complete Riemannian manifold, $D \subseteq M$ a precompact domain in $M$ and $h:D\subseteq M\longrightarrow\R^+$ a  non-negative function on $D$. Let $(M_\omega, g_\omega)$ be a rotationally symmetric model space. Then the \emph{$\omega$-symmetrization of $h$} is the function 
	$$h^{*_{\omega}}:B^\omega_{s_{\omega}(D)}(o_\omega)\longrightarrow\R$$ \noindent defined, for all $x^* \in  D^{*_{\omega}}=B^\omega_{s_{\omega}(D)}(o_\omega)$, by
	
	\begin{equation*}
		h^{*_{\omega}}(x^*)=\sup\left\{t\geq 0\,|\, x^*\in D(t)^{*_\omega}\right\}.
	\end{equation*}
	
	
	 When it is clear from the context, we write  $h^{*}$  instead of $h^{*_{\omega}}$, $D^*$ instead of $D^{*_{\omega}}$ and $s(D)$ instead of $s_{\omega}(D)$.
\end{definition}

\begin{remark}
An alternative, and equivalent definition of  symmetrization is given by the equality
\begin{equation*}
    h^{*_{\omega_b}}(x^*) 
    = h^{\sharp}\!\left(
        \, \Vol\!\big(B^{\omega_b}_{r_o(x^*)}(o)\big)
      \right)
\end{equation*}
	\noindent where $o \in M_{w_{b}}$ is the center of the model $M_{w}$, and the function $h^{\sharp}$ is the {\em decreasing rearrangement} of $h$, which is, in its turn, defined as the real function $h^{\sharp}: [0, \Vol(D)] \rightarrow \erre$ with
	$$h^{\sharp}(\tau)=\begin{cases} ess \,\,sup_D h \,\,\text{if}\,\, \tau=0\\
	inf\{ t \geq 0 /\Vol(D(t)) \leq \tau\} \,\,\text{if}\,\, \tau>0
	\end{cases}$$
	\end{remark}
\begin{remark}\label{properties}\
\begin{enumerate}

\item  The function $h^*$ depends only on the geodesic distance to the center $o_\omega$ of the ball $D^*$ in $M_\omega$ and is non-increasing. Namely, we have that 
$$h^*(x^*)=h^*(r_{o_{w}}(x^*))$$
\noindent Hence, we have that $h^*:[0,S(D)] \rightarrow [0,T]$ and that $h^{*'}(r) \leq 0\,\,\forall r \in [0,s(D)]$.



\item  The functions $h$ and $h^*$ are equimeasurable, in the sense that, for all $t\geq 0$,
		
		\begin{equation*}
			\Vol_M\left(\left\{x\in D\,|\,h(x)\geq t\right\}\right)=\Vol_{M_\omega}\left(\left\{x^*\in D^*\,|\,h^*(x^*)\geq t\right\}\right)
		\end{equation*}
		
		\item Moreover, we have the Hardy-Littlewood inequality
		\begin{equation*}
			\int_D h d\sigma \leq \int_{D^*} h^* d\widetilde{\sigma}
		\end{equation*}
		\item  Given $h_1, h_2:D \to \erre$ smooth and non-negative, if $h_1 \leq h_2$, then $h_1^* \leq h_2^*$.
	\end{enumerate}
	\end{remark}
	
	With these observations in hand, we have the following
	
	\begin{definition}\label{defR}
	Let $(M^n, g)$ be a complete Riemannian manifold and let $(M_\omega, g_\omega)$ be a rotationally symmetric model space. Let us consider a precompact domain $D \subseteq M$  and a  non-negative function on $D$,  $h: D \subseteq M\longrightarrow\R^+$. Then, we have the level sets $D(t)$ defined in Definition \ref{def:simfuncprevi} and we consider its symmetrizations $D(t)^*$. Then, let us define the {\em rearranged radius function}
	$$\widetilde{r}_{h}: [0, T] \rightarrow [0, s(D)]$$
	
	\noindent such that, for all $t \in [0, T)$, $\widetilde{r}_{h}(t)$ is defined as the radius of the symmetrization 
	$$D(t)^*=B_{\widetilde{r}_{h}(t)}^\omega(o_\omega)$$
	\noindent satisfying
	\begin{equation*}
	\Vol\left(D(t)\right)=\Vol\left(B^\omega_{\widetilde{r}_{h}(t)}(o_\omega)\right).
	\end{equation*}
	\end{definition}
	\noindent Note that $\tilde{r}_h(0) = s(D)$ and $\lim_{t \to T^-} \tilde{r}_h(t) = 0$.
	\medskip
	
	\begin{remark}\
	 For all $t \in [0,T]$, we have that $D(t)^*=B^\omega_{\widetilde{r}_{h}(t)}(o_\omega)$. Then
	$$x^* \in D(t)^*=B^\omega_{\widetilde{r}_{h}(t)}(o_\omega)\,\,\,\text{iff}\,\,\, r_{o_w}(x^*) \leq \widetilde{r}_{h}(t)$$ 
	\noindent so we have, given $x^*\in B^w_{s(D)}(o_w)$, that
	$$
	\begin{aligned}
	h^*(x^*)&=h^*(r_{o_{w}}(x^*))=\sup\left\{t\geq 0\,|\, x^*\in D(t)^{*_\omega}\right\}\\&=\sup\left\{t\geq 0\,|\, r_{o_w}(x^*) < \widetilde{r}_{h}(t)\right\}=t_{x^*}
	\end{aligned}$$
	\noindent for some $t_{x^*} \in [0,T]$. Therefore, if $t>t_{x^*}$, then $\widetilde{r}_{h}(t) < r_{o_w}(x^*)$, and hence $x^* \notin B^w_{\widetilde{r}(t)}(o_w)$.
	
	Note  that, as $D(0)=D$, then $D(0)^*=D^*$, i.e., $\widetilde{r}_{h}(0)=s(D)$, the radius defined in Definition \ref{def:Symm}, and $D^*=B^\omega_{\widetilde{r}_{h}(t)}(o_\omega)$. On the other hand, as  $\Vol(D(t))=0\,\,\forall t \geq T$, then $\widetilde{r}_{h}(t)=0\,\,\forall t \geq T$.
	\end{remark}

Given a fixed funtion $h$, if there is no confusion and to simplify the notation, we shall denote as $\widetilde{r}$ the function $\widetilde{r}_{h}$ above defined. 
\subsection{Regularity of the {\em rearranged radius  function}}\

Now, we are going to study the regularity of the function $\widetilde{r}_{u_{D}}$, where $u_{D}$ is the solution of the Poisson problem \eqref{poisson4}, with data function $f\in L^2(D)$ such that $f>0\,\text{a.e. in}\, D$. 

As we have mentioned in the introduction, when $f \in L^2(D)$, then the solution $u_D$ of \eqref{poisson4} belongs to the Sobolev space $u_D \in W^{2,2}(D) \subseteq W^{1,1}(D)$, (see \cite{GT}, Theorems 8.8 and 8.12). We are going to show in the following Theorem \ref{abscont} that the symmetrization $u_D^*$ is the inverse of the (locally) absolutely continuous rearranged radius function $\widetilde{r}_{u_{D}}$, and hence, applying Zarecki's criterion, that $u_D^*$ is locally absolutely continuous too.
	
	We start recalling the definition of local absolute continuity of a function:
	\begin{definition}[Local Absolute Continuity]
A function $f: [0, T) \to \mathbb{R}$ is said to be locally absolutely continuous on $[0, T)$, denoted $f \in AC_{\text{loc}}([0, T))$, if $f$ is absolutely continuous on every compact subinterval $[0, t_0] \subset [0, T)$ for every $t_0 < T$.
\end{definition}
	
	
	\begin{theorem}\label{abscont}
	Let $(M^n, g)$ be a complete Riemannian manifold, $D \subseteq M$ a bounded domain in $M$, with smooth boundary $\partial D$. Let $(M_\omega, g_\omega)$ be a rotationally symmetric model space. Let $u_D$ the solution of 
$$\Delta_g u =- f \quad \text{in } D$$
\noindent with $ f \in L^2(D)$ and such that $f>0\,\text{a.e. in}\, D$.

	Then:
	\begin{enumerate}
	\item The functions $\widetilde{r}_{u_{D}}: [0, T) \rightarrow (0, s(D)]$ and $u_D^*: (0,s(D)] \rightarrow [0,T)$, satisfy that
	$$ u_D^* \circ \widetilde{r}_{u_{D}}(t)=t\,\,\,\forall t \in [0,T)$$
	\item   The rearranged radius  function $\widetilde{r}_{u_{D}}: [0, T) \rightarrow (0, s(D)]$, is locally absolutely continuous, ($AC_{loc}$), in $[0, T)$.
	\item  The  rearranged radius  function $\widetilde{r}_{u_{D}}: [0, T) \rightarrow (0, s(D)]$  is differentiable a.e. in $[0,T)$ and for almost all $t \in [0,T)$ we have
	\begin{equation*}
		\widetilde{r}'_{u_{D}}(t)=-\dfrac{\int_{\Gamma(t)}\Vert\nabla^M u_D\Vert^{-1}\,d\sigma_t}{\Vol\left(S_{\widetilde{r}(t)}^\omega\right)} < 0
	\end{equation*}
	\item Hence, as $\widetilde{r}_{u_{D}}(0)=s(D)$ and $\lim_{t \to T}\widetilde{r}_{u_{D}}(t)=0$, $\widetilde{r}_{u_{D}}$ is  in $AC_{\text{loc}}([0, T))$ and $\widetilde{r}'_{u_{D}} <0$ a.e. in $[0,T)$, then $\widetilde{r}_{u_{D}}$ is strictly monotone, and hence, bijective.
\end{enumerate}
	\end{theorem}
		\begin{proof}
	
	We prove first assertion (1). To see that 
$$ u_D^*(\widetilde{r}(t))= t\,\,\, \forall t \in [0,T)$$

\noindent we proceed in the following way: given $t \in R_h$, $\widetilde{r}(t) \in (0,s(D)]$, so $\widetilde{r}(t) =r_{o_{\omega}}(x^*)$ for some $x^* \in B^{w,n}_{s(D)}(o_{\omega})$. Hence, as $u_D^*$ is a radial function, we have 
$$
\begin{aligned}
u_D^*(\widetilde{r}(t))&=u_D^*(r_{o_{\omega}}(x^*))=\sup\left\{s\geq 0\,|\, x^*\in D(s)^{*_\omega}\right\}\\&=\sup\left\{s\geq 0\,|\, r_{o_w}(x^*) \leq \widetilde{r}(s)\right\}=t
\end{aligned}
$$

Now, to prove assertion (2), fix an arbitrary $t_0 \in (0, T)$. We must prove that $\tilde{r}(t)$ is absolutely continuous on the compact interval $[0, t_0]$. To do that, we shall see that $\widetilde{r}(t)$ is the composition of two functions, one absolutely continuous  and the other Lipschitzian.


Let us denote as $T=ess \, sup_D u_D$. Then, as $D(0)=\{ u_D >0\}=D$ and $\Vol(D(T))=\Vol(\{u_D >T\})=0$, then by its defintion, $\widetilde{r}(0)=s(D)$ and $\lim_{t \to T^-} \tilde{r}_h(t) = 0$. The Schwarz symmetrization of $D$ in the model space $M_w$, denoted as $D^*$, is a geodesic ball in $M_w$ of radius $s(D)$, $B^w_{s(D)}(o_w) \subseteq M_w$, with $\Vol (D)=\Vol(B^w_{s(D)}(o_w))$. Then, let us define 
$$\Phi_w: [0, s(D)] \subseteq \erre^+ \rightarrow [0, \Vol(D^*)]\subseteq \erre^+$$
\noindent  as 
	$$\Phi_w(r):=\Vol(B^w_r(o_w))=\c_n\int_0^r w^{n-1}(s) ds$$
	\noindent where $\c_n:=\Vol(S^{w_{0},n-1}_1)$.
	
	This function $\Phi_w$ satisfies that 
	$$\Phi_w'(r)=\Vol(S^w_r(o_w)) >0\,\forall r\in [0,s(D)]$$
	\noindent  so $\Phi_w$ is  $C^1([0,s(D)])$, it is strictly monotone, (increasing), in $[0,s(D)]$, and hence, injective, possesing a global inverse 
	$$\Phi_w^{-1}:[0, \Vol(D^*)] \rightarrow [0,s(D)]$$
	\noindent  where, given $v\in [0, \Vol(D^*)]$, $\Phi_w^{-1}(v) \in [0,s(D)]$ is the radius of the geodesic ball in $M_\omega$, $B^w_{\Phi_{w}^{-1}(v)}(o_\omega)$, such that $v=\Vol(B^w_{\Phi_{w}^{-1}(v)}(o_\omega))$. It is evident that $\Phi_w^{-1}$ is also monotone, with $\Phi_w^{-1'}>0$ in $[0, \Vol(D^*)]$.
	
	On the other hand, let us consider the volume of the level sets of $u_D$, namely the distribution function $\mu:[0,T) \rightarrow (0,\Vol(D^*))]$ defined as $\mu(t)=\Vol(D(t))$, being $D(t)=\{x \in D / u_D(x) >t\}$. By definition of $\widetilde{r}(t)$, we have that, for all $t \in [0,T)$,
	$$\widetilde{r}(t)=\Phi_w^{-1}(\Vol(B^w_{\widetilde{r}(t)}(o_\omega))=\Phi_w^{-1}(\Vol(D(t))=\Phi_w^{-1} \circ \mu(t)$$
	
	To see that the function $\mu(t)$ is  absolutely continuous in $[0,t_0]$, we observe first that since $t_0 < T = \sup_D u_D$, the set $\{u_D > t_0\}$ has strictly positive measure:
$$\mu(t_0) = \text{Vol}(\{u_D > t_0\}) =: v_0 > 0$$
Because $\mu(t)$ is non-increasing, for every $t \in [0, t_0]$ we have:
$$0 < v_0 \le \mu(t) \le \mu(0) = \text{Vol}(D)$$
Thus, the image $\mu([0, t_0])$ is contained in the compact interval $[v_0, \text{Vol}(D)] \subset (0, \text{Vol}(D)]$.

Note that, in fact, as $D$ is connected, then $\Vol(\{t_1 <u_D\leq t_2\})>0$ for all $t_1<t_2< T$, so $\mu$ is strictly decreasing on $[0, T)$. In fact, since $\mu$ is clearly non-increasing, suppose for the sake of contradiction that there exist $0 \le t_{1} < t_{2} < T$ such that $\mu(t_{1}) = \mu(t_{2})$. Then
\begin{equation*}
    \operatorname{Vol}\bigl(\{x \in D : t_{1} < u_{D}(x) \le t_{2}\}\bigr) = \mu(t_{1}) - \mu(t_{2}) = 0.
\end{equation*}
Consider the truncation
\begin{equation*}
    v := \min\bigl(\max(u_{D}, t_{1}), t_{2}\bigr).
\end{equation*}
Since $s \mapsto \min(\max(s, t_{1}), t_{2})$ is globally Lipschitz and $u_{D} \in W_{0}^{1,2}(D)$, it follows from the chain rule in Sobolev spaces (Stampacchia's lemma) that $v \in W^{1,2}(D)$ and
\begin{equation*}
    \nabla v = \chi_{\{t_{1} < u_{D} < t_{2}\}}\, \nabla u_{D} \quad \text{a.e.\ in } D.
\end{equation*}
Because $\{t_{1} < u_{D} < t_{2}\} \subset \{t_{1} < u_{D} \le t_{2}\}$ has measure zero, we obtain $\nabla v = 0$ a.e.\ in $D$. As $D$ is connected, $v$ must be constant a.e.\ in $D$. Moreover, since $t_{1} \ge 0$, the globally Lipschitz function $G(s) := \min(\max(s, t_{1}), t_{2}) - t_{1}$ satisfies $G(0) = 0$, whence $v - t_{1} = G(u_{D}) \in W_{0}^{1,2}(D)$ (in particular, the boundary trace of $v$ on $\partial D$ is $\min(\max(0, t_{1}), t_{2}) = t_{1}$). Being constant a.e.\ on the precompact domain $D$ and vanishing on $\partial D$, the function $v - t_{1}$ must vanish identically a.e.\ in $D$, that is,
\begin{equation*}
    \min\bigl(\max(u_{D}, t_{1}), t_{2}\bigr) = t_{1} \quad \text{a.e.\ in } D.
\end{equation*}
Since $t_{1} < t_{2}$, this implies $u_{D} \le t_{1}$ a.e.\ in $D$, and therefore $T = \operatorname{ess\,sup}_{D} u_{D} \le t_{1}$, contradicting the choice $t_{1} < T$. Hence $\mu$ is strictly decreasing on $[0, T)$ (and consequently so is $\tilde{r}$).

On the other hand, since $u_D \in W^{2,2}(D)$, Stampacchia's Lemma (\cite{KiS}), ensures that the critical set $Z = \{x \in D \mid \nabla u_D(x) = 0\}$ satisfies $\text{Vol}(Z) = 0$. Applying the coarea formula to $u_D$ yields:
$$\mu(t_1) - \mu(t_2) = -\int_{t_1}^{t_2} \left( \int_{\{u_D = t\}} \frac{1}{\|\nabla u_D\|} d\sigma_t \right) dt.$$
The integrand $g(t) = \int_{\{u_D = t\}} \|\nabla u_D\|^{-1} d\sigma_t$ belongs to $L^1([0, t_0])$ due to $u_D \in W^{2,2}(D)$. Since $\mu(t)$ is represented as the indefinite integral of an $L^1$ function on $[0, t_0]$, it follows that $\mu$ is absolutely continuous in $[0,t_0]$.

Now, let us see that $\Phi_w^{-1}$ is Lipschitz continuous in $[v_0, \Vol(D)]$. To see this, recall that $\Phi_w(r) = c_n \int_0^r w^{n-1}(s) ds$. Near $r = 0$, $\Phi_w(r) \sim r^n$, so its inverse behaves near zero as $\Phi_w^{-1}(v) \sim v^{1/n}$, with derivative $(\Phi_w^{-1})'(v) \sim v^{1/n - 1}$. 
The derivative $(\Phi_w^{-1})'(v)$ has a singularity only at $v = 0$. 

However, on the interval $[v_0, \text{Vol}(D)]$, $v \ge v_0 > 0$ is strictly bounded away from zero. Consequently, $\Phi_w^{-1}$ is of class $C^1$ on $[v_0, \text{Vol}(D)]$. Since any $C^1$ function on a compact interval is Lipschitz continuous, $\Phi_w^{-1}$ is Lipschitz continuous on $[v_0, \text{Vol}(D)]$ with Lipschitz constant:
$$L = \sup_{v \in [v_0, \text{Vol}(D)]} |(\Phi_w^{-1})'(v)| < \infty.$$


To finish the proof, let us recall that it is a standard result in real analysis that the composition of a Lipschitz function with an absolutely continuous function is absolutely continuous. Specifically, for any finite collection of disjoint subintervals $(a_k, b_k) \subset [0, t_0]$:
$$\sum_k |\tilde{r}(b_k) - \tilde{r}(a_k)| = \sum_k |\Phi_w^{-1}(\mu(b_k)) - \Phi_w^{-1}(\mu(a_k))| \le L \sum_k |\mu(b_k) - \mu(a_k)|.$$
Given $\epsilon > 0$, since $\mu \in AC([0, t_0])$, there exists $\delta > 0$ such that whenever $\sum_k (b_k - a_k) < \delta$, we have $\sum_k |\mu(b_k) - \mu(a_k)| < \epsilon / L$, which implies:
$$\sum_k |\tilde{r}(b_k) - \tilde{r}(a_k)| < \epsilon.$$
Therefore, $\tilde{r}_{u_{D}}$ is absolutely continuous in $[0, t_0]$.



Since $t_0 \in (0, T)$ was chosen arbitrarily, $\tilde{r}$ is absolutely continuous on every compact subinterval $[0, t_0] \subset [0, T)$. Hence, $\tilde{r} \in AC_{\text{loc}}([0, T))$.


Finally, in order to prove assertion (3), $\widetilde{r}$ is differentiable a.e. in $[0,T)$ because  $\widetilde{r}$ is locally absolutely continuous, as we have proved above. Moreover, we have that 
$$\widetilde{r}'(t) = (\Phi_w^{-1})'(\mu(t)) \cdot \mu'(t)$$
\noindent and, as $u_D \in W^{2,2}(D) \subseteq W^{1,1}(D)$, then, as we have seen before at the beginning of this proof, we can apply the co-area formula for Sobolev functions/BV functions, (see \cite{EG}, \cite{AFP}), to  the volume $\mu(t)$ of the level sets of $u_D$, so its derivative is given by
	$$\mu'(t)=-\int_{\Gamma(t)}\Vert\nabla^M u_{D}\Vert^{-1}\,d\mu_t\,\,\text{a.e. in}\,\,[0,T)$$
	\noindent On the other hand, we have that, by definition of symmetrization, $\mu(t)=\Vol(D(t))=\Vol(D^*(t))=\Vol(B^w_{\widetilde{r}(t)})$, so 
	$$\mu'(t)=\Vol\left(S_{\widetilde{r}(t)}^\omega\right) \widetilde{r}'(t),\,\text{a.e. in}\,\,[0,T)$$
	\noindent and hence, for almost all values $t \in [0,T)$, we have 
	\begin{equation*}
		\widetilde{r}'(t)=-\dfrac{\int_{\Gamma(t)}\Vert\nabla^M u_{D}\Vert^{-1}\,d\mu_t}{\Vol\left(S_{\widetilde{r}(t)}^\omega\right)} < 0
	\end{equation*} 
\end{proof}

	We finish this set of results about the rearranged radius function with the following result, where we use the rearranged radius function $\widetilde{r}:[0,T) \rightarrow (0,s(D)]$ as a change of parameter to integrate the derivative of $u_D^*$ along its domain $[0,s(D)]$. 

	\begin{corollary}\label{Regular}\
	
	Let $(M^n, g)$ be a complete Riemannian manifold, $D \subseteq M$ a bounded domain in $M$, with smooth boundary $\partial D$ and let $(M_\omega, g_\omega)$ be a rotationally symmetric model space. Let $u_D \in W^{2,2}(D)$ the solution of 
$$\Delta_g u =- f \quad \text{in } D$$
\noindent with $0 \leq f \in L^2(D)$.

	Then:
	
	\begin{enumerate}

	\item The functions $\widetilde{r}: [0, T) \rightarrow [0, s(D)]$ and $u_D^*: [0,s(D)] \rightarrow [0,T]$, satisfies that
	\begin{enumerate}
\item[1.i)] {\em Chains's rule} $$(u_D^{*'}\circ \widetilde{r}) \widetilde{r'}= (u_D^{*}\circ \widetilde{r})'=1,\,\text{a.e. in }\, [0,T)$$
\item[1.ii)] {\em Change of Variables theorem}  

We have that $(u_D^{*'}\circ \widetilde{r}) \widetilde{r'} \in L^1([0,T])$ and, for all $t_1, t_2 \in [0,T)$,
	$$\int_{\widetilde{r}(t_1)}^{\widetilde{r}(t_2)} u_D^{*'}(r) dr=\int_{t_{1}}^{t_{2}} (u_D^{*'}\circ \widetilde{r}) \widetilde{r'} (t) dt=\int_{t_{1}}^{t_{2}} (u_D^{*}\circ \widetilde{r})'(t) dt$$
	\end{enumerate}
	\item Hence, for all $r=\widetilde{r}(t) \in \widetilde{r}([0,T)) = (0,s(D)]$,
	\begin{equation*}
		\begin{aligned}
		u_D^*(r)&=u_D^*(r)-u_D^*(s(D))=\int_{s(D)}^r u_D^{*'}(l) dl\\&=\int_{0}^{t} (u_D^{*'}\circ \widetilde{r}) \widetilde{r'} (s) ds=\int_{0}^{t} (u_D^{*}\circ \widetilde{r})'(s) ds
		\end{aligned}
		\end{equation*}
	\end{enumerate}
	\end{corollary}
	\begin{proof} \
		
To prove assertion (1.i), we must take into account that both $u_D^*\circ \widetilde{r}=id_{[0,T]}$ and $\widetilde{r}$, (applying Theorem \ref{abscont}),  are locally absolutely continuous functions in $[0,T]$. Hence, both functions are differentiable a.e. in $[0,T)$. Moreover, as $u_D^*$ is locally absolutely continuous too, it posses the N-property of Luzin, (by the Banach-Zarecki theorem, see \cite{St}). Hence, we apply the Chain Rule, as we can find it in \cite{St}, to the functions $u_D^*\circ \widetilde{r}$ and $\widetilde{r}$ in order to obtain the conclusion.

To prove assertion (1.ii), we apply Change of Variable Theorem, (see \cite{SV}, \cite{St}, Theorem (6.95)): we have that $u_D^*$ is locally  absolutely continuous in $(0,s(D)]$, and that $\widetilde{r}$ is differentiable a.e. in $[0,T)$. Hence, the fact that $u_D^*\circ \widetilde{r}=id_{[0,T]}$ is AC in $[0,T]$ is equivalent to the fact that $(u_D^{*'}\circ \widetilde{r}) \widetilde{r'} \in L^1([0,T])$ and
	$$\int_{\widetilde{r}(t_1)}^{\widetilde{r}(t_2)} u_D^{*'}(l) dl=\int_{t_{1}}^{t_{2}} (u_D^{*'}\circ \widetilde{r}) \widetilde{r'} (t) dt$$
	\noindent for all $t_1, t_2 \in [0,T]$.
	
Finally, to prove assertion (2) we argue as follows: as $\widetilde{r}$ is locally AC, then it is continuous in $[0,T)$ and differentiable a.e. in $[0,T)$. As, moreover, $\widetilde{r}(0)=S(D)$ and $\lim_{t \to T}\widetilde{r}(t)=0$, by the Intermediate Value Theorem we have that $\widetilde{r}([0,T))=(0,s(D)]$. It can be proved that, in addition, as $\widetilde{r'}(t) <0\,\,\text{a.e. in}\,\,[0,T)$, then $\widetilde{r}$ is strictly monotone and hence, bijective.

Hence, given $r \in (0,s(D)]$, as $u_D^*:(0,s(D)] \rightarrow \erre$ is locally absolutely continuous, we apply the Fundamental Theorem of Calculus, (see \cite{St}), to obtain, as $u_D^*(s(D))=u_D^*(\widetilde{r}(0))=0$, that
	\begin{equation*}
		\begin{aligned}
		u_D^*(r)&=u_D^*(r)-u_D^*(s(D))=\int_{s(D)}^r u_D^{*'}(l) dl\\&
		\end{aligned}
		\end{equation*}
		
		Now, let us consider, given $r \in (0,s(D)]$, the unique value $t\in [0,T)$ such that $\widetilde{r}(t)=r$. We use the change of variables $\widetilde{r}: [0,T) \rightarrow (0,s(D)]$, $l=\widetilde{r}(s)$, with $\widetilde{r}(0)= s(D)$ and $\lim_{t \to T}\widetilde{r}(t)=0$. Hence,  taking $t_1=0$ and $t_2=t \in (0,T]$, we have, for $r=\widetilde{r}(t) \in (0,s(D)]$:
	$$\int_{s(D)}^r u_D^{*'}(l) dl=\int_{\widetilde{r}(0)}^{\widetilde{r}(t)} u_D^{*'}(r) dr=\int_{0}^{t} (u_D^{*'}\circ \widetilde{r}) \widetilde{r'} (s) ds$$
	\noindent so we obtain, using (1.i) and (1.ii), 
	
	\begin{equation*}
		\begin{aligned}
		u_D^*(r)&=\int_{s(D)}^r u_D^{*'}(l) dl\\&
		=\int_{0}^{t} (u_D^{*'}\circ \widetilde{r}) \widetilde{r'} (s) ds
		=\int_{0}^{t} (u_D^{*}\circ \widetilde{r})'(s) ds
		\end{aligned}
		\end{equation*}


	\end{proof}

        \section{Main Result.}\label{sec3}

The fundamental tool to state our comparison is the Isoperimetric profile. Recall that the Isoperimetric profile of the manifold is a function which is defined for each manifold in the following way:
 
\begin{definition}(See \cite{Sa}, \cite{Cha1},\cite{Cha2})\

Let $(M,g)$ be an $n$-dimensional Riemannian manifold, complete and non-compact, $n \geq 2$. Define the {\em Isoperimetric profile} of $M$, as the function $\I_{M}: [0, \Vol(M)] \rightarrow \erre^+$, 
	$$I_{M}(v):=\Inf\left\{\Vol(\partial D)\, :\,\Vol(D)=v \right\}$$
	\noindent where $D$ varies over open and bounded domains of $M$ possessing compact closure and smooth boundary, with fixed volume $v$.
	\end{definition}

	As in Theorem \ref{abscont} and its Corollary \ref{Regular}, we shall consider $u_D$, the solution of the Poisson equation \eqref{poisson4} on a bounded domain with Dirichlet condition of the (smooth) boundary $\partial D$. If the data function $f \in L^2(D)$, and $f>0 \,\text{a.e.}\, in D$, then $u_D \in W^{2,2}(D)$, and we can conclude that the radial function $u_D^{*_{w}}$ is locally absolutely continuous. Moreover, by Stampacchia's lemma,  the set of critical ponts of $u_D$ and its symmetrization $u_D^{*_{w}}$ have both zero measure, and it can be applied the co-area formula for Sobolev functions on the level sets of $u_D$.
	
		
	We are going to present, in this setting, and following the technique established by McDonald in \cite{Mc}, a first approach to our main result, which shall be given by the following generalization of a lemma due to Faber and Krahn, (see Lemma 3.1 in \cite{Mc} and \cite{Cha1}). In order to apply this technique, we need to assume that the isoperimetric profile function $I_M$ is lower semicontinuous: while this assumption is automatically satisfied when $M$ is compact, (in this case, $I_M$ is in fact continuous as we can see in \cite{R}), it doesn't occurs the same when the manifold $M$ is complete and non-compact, as we can see with a counter-example due to S. Nardulli and P. Pansu in \cite{NP},(see too \cite{R}). Nevertheless, in \cite{R} it was proved that, in this case, the isoperimetric profile is continuous assuming the existence of an exhaustion function defined on $M$ which is $C^\infty$ strictly convex and Lipschitz continuous. Also in \cite{R}, it was proved that this condition is satisfied by the complete and non-compact Riemannian manifolds with strictly positive curvature and also by the Cartan-Hadamard manifolds.

	\begin{lemma}\label{mac2}
	Let $(M^n,g)$ be a complete and non-compact Riemannian manifold, ($n \geq 2$). Let us suppose that its isoperimetric profile function $I_M$ is lower semicontinuous. Let us consider $(M_w,g_w)$ a rotationally symmetric space as the model space of symmetrization.
	Let $u_D \in W^{2,2}(D)$ the solution of 
$$\Delta_g u =- f \quad \text{in } D$$
\noindent with $ f \in L^2(D)$ and such that $f>0\,\,\text{a.e. in}\,\, D$. 
	Then, we have that, a. e. in $[0,T)$,
	
	\begin{equation}\label{ineqlemma2}
	\begin{aligned}
	\int_{\Gamma(t)} \Vert \nabla^M u_D\Vert d\sigma_t &\geq \bigg(\frac{I_{M}(\Vol(B^{\omega}_{\widetilde{r}(t)}))}{\Vol(S^{\omega}_{\widetilde{r}(t))})}\bigg)^2{\rm vol}\left(S^{\omega}_{\widetilde{r}(t))}\right) \left(\frac{-1}{\widetilde{r}'(t)}\right)
	\end{aligned} 
		\end{equation}

	\end{lemma}

	\begin{proof}
	We proved in Theorem \ref{abscont} that the function $\widetilde{r}_{u_{D}}: [0, T] \rightarrow [0, s(D)]$, is locally absolutely continuous on $[0,T)$, is differentiable a.e. in $[0,T)$ and its derivative is given by 
	
	\begin{equation}\label{lemeq1}
		\widetilde{r}'_{u_{D}}(t)=-\dfrac{\int_{\Gamma(t)}\Vert\nabla^M u_D\Vert^{-1}\,d\nu_t}{\Vol\left(S_{\widetilde{r}(t)}^{\omega}\right)} < 0\,\,\,\text{a.e. in }\,[0,T)
	\end{equation}

On the other hand, using Cauchy-Schwarz-Holder's inequality we have
	
	\begin{equation}\label{lemeq2}
	\Vol(\Gamma(t)) \leq \bigg(\int_{\Gamma(t)} \Vert \nabla^M u_D\Vert d\sigma_{\Gamma(t)}\bigg)^{\frac{1}{2}} \bigg(\int_{\Gamma(t)} \Vert \nabla^M u_{D}\Vert^{-1} d\sigma_t\bigg)^{\frac{1}{2}}	
	\end{equation}
	\noindent where equality holds if and only if $\Vert \nabla u_{D} \Vert$ is constant on $\Gamma(t)$.
	
	From equation (\ref{lemeq1}) and  inequality  (\ref{lemeq2})  we obtain, a.e. in $[0,T)$,
	\begin{equation}\label{lemeq3}
	\begin{aligned}
	\int_{\Gamma(t)} \Vert \nabla^M u_{D}\Vert d\sigma_{t} &\geq (\Vol(\Gamma(t)))^2 \frac{1}{\int_{\Gamma(t)} \Vert \nabla^M u_{D}\Vert^{-1} d\sigma_{t}}\\&= (\Vol(\Gamma(t)))^2\frac{1}{-\widetilde{r}'(t)\big(\Vol\left(S^{w,n-1}_{\widetilde{r}(t)}\right)\big)}
	\end{aligned}
	\end{equation}
	
	Furthermore, for almost every $t \in (0, T)$, the superlevel set $D(t)$ is an open set of finite perimeter. By smooth approximation of sets of finite perimeter in Riemannian manifolds, and the lower semicontinuity of the isoperimetric profile $I_M$:
\begin{equation}
\label{eq:isoperimetric_profile_bound}
\operatorname{Vol}(\Gamma(t)) = P(D(t)) \ge I_M(\operatorname{Vol}(D(t))) = I_M(\operatorname{Vol}(B_{\tilde{r}(t)}^w)).
\end{equation}
	 So we obtain the desired inequality, a.e. in $[0,T)$:
	
	\begin{equation}\label{lemeq5}
	\begin{aligned}
	\int_{\Gamma(t)} \Vert \nabla^M u_D\Vert d\sigma_t &\geq (\Vol(\Gamma(t)))^2 \frac{1}{\int_{\Gamma(t)} \Vert \nabla^M u_D\Vert^{-1} d\sigma_{t}}\\&\geq (\Vol(\Gamma(t)))^2\frac{1}{-\widetilde{r}'(t)\big(\Vol\left(S^{w}_{\widetilde{r}(t)}\right)\big)}\\
    &\geq \big( I_{M}(\Vol(D(t)))\big)^2\frac{1}{-\widetilde{r}'(t)\big(\Vol\left(S^{w}_{\widetilde{r}(t)}\right)\big)}\\&=\left( \frac{I_M(\operatorname{Vol}(B_{\tilde{r}(t)}^w))}{\operatorname{Vol}(S_{\tilde{r}(t)}^w)} \right)^2 \operatorname{Vol}(S_{\tilde{r}(t)}^w) \left( \frac{1}{-\tilde{r}'(t)} \right)\cdot
	\end{aligned}
		\end{equation}
		
		\end{proof}

    Using this Lemma, we have the following central result, which provides a Talenti-type comparison for Riemannian manifolds in terms of its  isoperimetric profile, restricted to the volume of the geodesic balls in the model space $M_w$.
    

\begin{theorem}[Talenti-type comparison theorem]
\label{MainTheorem}
Let $(M^n, g)$ be a complete, non-compact Riemannian manifold ($n \ge 2$). Let us suppose that its isoperimetric profile function $I_M$ is lower semicontinuous.  Let $D \subset M$ be an open precompact domain with smooth boundary $\partial D$. Let $M_w$ be a rotationally symmetric model space centered at $o_w \in M_w$. Let $u_D \in W^{2,2}(D) \cap W_0^{1,2}(D)$ be the weak solution of the Poisson problem
\begin{equation}
\begin{cases}
\Delta^M u + f = 0 & \text{in } D,\\
u = 0 & \text{on } \partial D,
\end{cases}
\end{equation}
with $ f \in L^2(D)$ and such that $f>0\,\,\text{a.e. in}\,\, D$. 

Then the Schwarz symmetrization $u_D^{*_w}$ of $u_D$ into $M_w$ satisfies the pointwise comparison estimate:
\begin{equation}
\label{maineq}
u_D^{*_w}(r) \le \int_r^{s(D)} \left( \frac{\operatorname{Vol}(S_t^w)}{I_M(\operatorname{Vol}(B_t^w))} \right)^2 \frac{\int_0^t f^*(s) w^{n-1}(s) ds}{w^{n-1}(t)} \, dt \quad \forall r \in [0, s(D)],
\end{equation}
where $I_M$ is the isoperimetric profile of $M$, $s(D)$ is the radius of the geodesic ball $B_{s(D)}^w \subset M_w$ such that $\operatorname{Vol}(B_{s(D)}^w) = \operatorname{Vol}(D)$, and $f^*$ is the Schwarz rearrangement of $f$.
\end{theorem}
\begin{proof}
Let $u_D \in W^{2,2}(D) \cap W_0^{1,2}(D)$ be the weak solution to $\Delta^M u_D + f = 0$ in $D$. Let $T := \mathrm{ess\,sup}_D u_D \in (0, \infty]$. For each $t \in [0, T)$, we have defined the superlevel sets $D(t) := \{x \in D : u_D(x) > t\}$ and its boundaries $\Gamma(t) := \{x \in D : u_D(x) = t\}$.

For any fixed $t \in [0, T)$, consider the truncated test function $\varphi(x) := (u_D(x) - t)_+ = \max\{u_D(x) - t, 0\}$. Since $u_D \in W_0^{1,2}(D)$, we have $\varphi \in W_0^{1,2}(D)$ with gradient $\nabla^M \varphi = \nabla^M u_D \, \chi_{\{u_D > t\}}$. Inserting $\varphi$ into the weak formulation $\int_D \langle \nabla^M u_D, \nabla^M \varphi \rangle \, d\sigma = \int_D f \varphi \, d\sigma$ yields:
\begin{equation}
\label{eq:step1_weak}
\int_{D(t)} \Vert \nabla^M u_D\Vert^2 \, d\sigma = \int_{D(t)} f(x) (u_D(x) - t) \, d\sigma.
\end{equation}
The function $H(t) := \int_{D(t)} \Vert\nabla^M u_D\Vert ^2 \, d\sigma$ is non-increasing and locally absolutely continuous on $[0, T)$. Differentiating $H(t)$ with respect to $t$ for almost every $t \in (0, T)$ and applying the Sobolev coarea formula gives:
\begin{equation}
\label{eq:step1_lhs_diff}
-\frac{d}{dt} \int_{D(t)} \Vert\nabla^M u_D\Vert ^2 \, d\sigma = \int_{\Gamma(t)} \Vert \nabla^M u_D\Vert \, d\sigma_t.
\end{equation}
On the right-hand side of \eqref{eq:step1_weak}, differentiating with respect to $t$ yields:
\begin{equation}
\label{eq:step1_rhs_diff}
-\frac{d}{dt} \int_{D(t)} f(x) (u_D(x) - t) \, d\sigma = \int_{D(t)} f(x) \, d\sigma.
\end{equation}
Equating \eqref{eq:step1_lhs_diff} and \eqref{eq:step1_rhs_diff}, we obtain the exact integral identity for almost every $t \in (0, T)$:
\begin{equation}
\label{eq:coarea_flux_identity}
\int_{\Gamma(t)} \Vert\nabla^M u_D\Vert \, d\sigma_t = \int_{D(t)} f \, d\sigma.
\end{equation}

	

    
Now, let us apply Lemma \ref{mac2} to the function $u_D$, and Hardy-Littlewood rearrangement inequality, to obtain, almost everywhere $t \in [0,T]$:
		
		\begin{equation}\label{ineqlemma2bis}\begin{aligned}
	\int_{B_{\widetilde{r}(t)}^{w} } f^* d\tilde{\sigma}\geq \int_{D(t)} f \, d\sigma&=\int_{\Gamma(t)} \Vert \nabla^M u_D\Vert d\sigma_t\\
    \geq&  \bigg(\frac{I_M(\Vol( B^{w,n}_{\widetilde{r}(t))})\big)}{\Vol(S^{w,n-1}_{\widetilde{r}(t))})}\bigg)^2\Vol(S^{w,n-1}_{\widetilde{r}(t))}) \big(\frac{1}{-\widetilde{r}'(t)}\big)
		\end{aligned}
			\end{equation}

		But, by Corollary \ref{Regular}, we know that the function $u^{*}_D$ satisfies the equality
		$$\frac{d}{ds}u_D^{*}(s)=\frac{1}{\widetilde{r}'(\widetilde{r}^{-1}(s))}\,\,\text{a.e. in}\,\,[0,s(D)]$$
		\noindent Hence, for almost all  $t \in [0,T]$, we can write:
	
	\begin{equation}\label{eq:1'}
	\begin{aligned}
		\frac{d}{ds}\vert_{s=\widetilde{r}(t)} u_D^*(s)=u_D^{*}{'}(\widetilde{r}(t))=\dfrac{1}{\widetilde{r}{'}(t)}
	\end{aligned}
	\end{equation}
	
	Taking into account that 
$$
\frac{\int_{B_{\widetilde{r}(t)}^{w} } f^* d\tilde{\sigma}}{\Vol(S^{w,n-1}_{\widetilde{r}(t))})}=\frac{\int_0^{\widetilde{r}(t)}f^*(s)w^{n-1}(s)ds}{w^{n-1}(\widetilde{r}(t))}$$
	
	Then, from equations (\ref{ineqlemma2bis}), and (\ref{eq:1'}) we conclude that, for almost all  $t \in [0,T]$,
    
	\begin{equation}\frac{\int_{B_{\widetilde{r}(t)}^{w} } f^* d\tilde{\sigma}}{\Vol(S^{w,n-1}_{\widetilde{r}(t))})}	\geq  \bigg(\frac{I_M(\Vol( B^{w,n}_{\widetilde{r}(t))})\big)}{\Vol(S^{w,n-1}_{\widetilde{r}(t))})}\bigg)^2 \left(-u_D^{*}{'}\ \left(\widetilde{r}(t)\right)\right).
		\end{equation}

Now, using the fact that $\widetilde{r}$ is bijective and absolutely continuous, and hence, it posses the $N$-property of Luzin we obtain that for almost all $r \in [0,s(D)]$, 
	\begin{equation} -u_D^{*}{'}\ \left(r\right)\bigg(\frac{I_M(\Vol( B^{w,n}_r\big)}{\Vol(S^{w,n-1}_{{r}})}\bigg)^2 \leq \frac{\displaystyle\int_0^{r}f^*(s)w^{n-1}(s)ds}{w^{n-1}(r)} \cdot
		\end{equation}
Thence, for almost all $r \in [0,s(D)]$,
    \begin{equation}\label{derineq}
    \begin{aligned}
-(u^*_D)'(r)\leq &\left(\frac{{\rm vol}\left(S^w_r\right)}{I_M({\rm vol}\left(B^w_r)\right)}\right)^2\frac{\displaystyle\int_0^rf^* (t)w^{n-1}(t)dt}{w^{n-1}(r)}      \end{aligned}
    \end{equation}
    Finally, by integration between $r$ and $s(D)$ the main theorem is  proved, having into account that, as $u^*_D$  is locally absolutely continuous, we can apply the Fundamental Theorem of Calculus. 
\end{proof}

\begin{remark}

Talenti-type inequality \eqref{maineq} is equivalent to the model-free form of Talenti inequality presented in volume variables, as we can find it in most of the literature, such as in the works \cite{MV}, \cite{DH} or \cite{Kes}:

\begin{equation}\label{volvar}
u^\#(s) \le \int_s^{|D|} \frac{1}{I_M(\xi)^2} \left( \int_0^\xi f^\#(\tau) \, d\tau \right) d\xi
\end{equation}

To see this, we perform a change of variables to the volume variable $\xi = \mathrm{Vol}(B_t^w)$. Then, having into account that, as the volume element satisfies $d\xi = \mathrm{Vol}(S_t^w) \, dt = c_n w^{n-1}(t) \, dt$, we have $dt = \frac{d\xi}{\mathrm{Vol}(S_t^w)}$ and  that the decreasing rearrangement in volume satisfies $u^\#(\xi) = u_D^*(r)$ and $f^\#(\tau) = f^*(s)$ with $\tau = \mathrm{Vol}(B_s^w)$, we obtain that the inner integral in \eqref{maineq} transforms into:
    \[
    \int_0^t f^*(s) \mathrm{Vol}(S_s^w) \, ds = \int_0^\xi f^\#(\tau) \, d\tau
    \]
    \noindent so, substituting these terms into the outer integral in \eqref{maineq} yields, (here we write $\Vol(D)=|D|$):

\[
 \int_s^{|D|} \frac{1}{I_M(\xi)^2} \left( \int_0^\xi f^\#(\tau) \, d\tau \right) d\xi
\]
\noindent Hence, we arrive to the model-free form of Talenti inequality stated above in \eqref{volvar}.
We present the Talenti inequality in the form \eqref{maineq} to emphasize the underlying model with respect to which symmetrization is carried out. As we shall see, this strategy will prove particularly fruitful, both in establishing a unified framework that encompasses several geometric settings and in developing its applications.

\end{remark}


\section{Talenti type inequalities}\label{secTal.1}\

In this section, we establish a series of Talenti-type inequalities as consequences of our main result, Theorem \ref{MainTheorem}. We shall assume that the isoperimetric factor $\Psi(r)=\left(\frac{\mathrm{Vol}(S_r^w)}{I_M(\mathrm{Vol}(B_r^w))}\right)^2$ is  bounded from above by an  {\em adaptability} function $\Psi_{\text{req}}$ tailored to the behavior of the isoperimetric profile of $M$, restricted to the volume $\mathrm{Vol}(B_r^w)$ . 

We shall describe this general assumption, (which we shall see it has multiple implications), by saying that the isoperimetry of $M$ is {\em $M_w$-tamed} by the adaptability function $\Psi_{\text{req}}$. We also shall assume, as we have indicated at the beginning of Section \ref{sec3}, that the isoperimetric profile function of the complete and non-compact manifold $M$ is lower semicontinuous, hypothesis which, as we shall explain, it shall be accomplished in the settings where we shall apply our results.

As we shall see, the choice of the adaptability function $\Psi_{\text{req}}$  in Theorem \ref{MainTheorem} plays a dual role: it is key to deriving these  Talenti-type inequalities and crucial for determining the model space with respect to which the symmetrization is performed.

We begin in Subsection \ref{subsection1} with a general theorem,  Theorem \ref{MainTheoremg}, where it is assumed that the isoperimetry of $M$ is {\em $M_w$-tamed} by the adaptability function $\Psi_{\text{req}}$. Following this result, we have  Theorem \ref{TeoConstant} -a direct consequence of Theorem \ref{MainTheoremg}- where we assume that the 
adaptability function is $\Psi_{\text{req}}=\frac{1}{C^2}$, (an assumption which is a direct generalization of McDonald's isoperimetric condition with comparison space $M_w$ defined in Definition \ref{isopcond}). In this case, the Talenti bound is achieved by symmetrizing with respect to any rotationally symmetric space. A direct consequence of Theorem \ref{TeoConstant} is McDonald's  Theorem \ref{mcresult} in \cite{Mc}, where it was assumed that $M$ admits a generalized isoperimetric inequality with respect $M_w$, with constant $C=1$. In this case, rotationally symmetric spaces of constant curvature act as models for the comparison.

In subsection \ref{eucmodel}, by choosing as the adaptability function $\Psi_{\text{req}}$ a  specific constant C based on the interplay, given in Lemma \ref{isopprofsobolevct1}, between the isoperimetric profile and the isoperimetric constants of a manifold , we obtain,  as a direct consequence of Theorem \ref{TeoConstant}, Theorem \ref{talenti2}. This result is a Talenti-type inequality under a quite general and unifying geometric assumption, namely, that the underlying manifold M possesses a positive n-isoperimetric constant, $\I_n(M)>0$. In this setting, the Euclidean space serves as the comparison model.

As a consequence of Theorem \ref{talenti2}, we obtain Theorem \ref{corTalHad}, a Talenti-type inequality for Cartan-Hadamard manifolds using the Euclidean space as the model space, a result which is totally new for dimensions bigger or equal than 5, and Theorem \ref{talenti3}, recovering Theorem \ref{dhresult}, for complete manifolds with nonnegative Ricci curvature in \cite{DH}. Theorem \ref{corTalHad} and Theorem \ref{talenti3} represents comparison results across various (and, in some sense, curvature-complementary) geometric contexts.

Finally, the last Subsection \ref{hypmodel} is devoted to establishing in Theorem \ref{talenti4} a new and  alternative Talenti-type theorem for Cartan-Hadamard manifolds where the hyperbolic space serves as the model space instead. To achieve this, we employ a non-constant adaptability function $\Psi_{\text{req}}$ carefully tailored to the behavior of the isoperimetric profile of such manifolds, applying directly Theorem \ref{MainTheorem}. Using these techniques, we have not been able to go further in characterizing the case of equality than what has been achieved in the known literature.

\subsection{An immediate consequence}\label{subsection1}\

The first consequence of the main theorem is following:

 \begin{theorem}\label{MainTheoremg}
        
        Let $(M^n,g)$, ($n \geq 2$), be a complete and non-compact Riemannian manifold such that its isoperimetric profile $I_M$ is lower semicontinuous. Let $D\subset M$ be an open precompact domain of $M$ with non-empty and smooth boundary. Let $M_w$ a model space.  Let $u_D \in W^{2,2}(D)$ the solution of 
$$\Delta_g u =- f \quad \text{in } D$$
\noindent with $f \in L^2(D)$ and $f>0\,\,\text{a.e. in}\,\,\, D$.

 Let us suppose that there exists a measurable and non-negative function $\Psi_{\text{req}}:[0,\, {\rm vol}(D)]\to \mathbb{R^+}$ such that $\Psi_{\text{req}} \in L^2([0,\, {\rm vol}(D)])$ and that
$$
\left(\frac{{\rm vol}\left(S^w_r\right)}{I_M({\rm vol}\left(B^w_r)\right)}\right)^2\leq \Psi_{\text{req}}(r), \quad r\in[0,s(D)],
$$
where $I_M$ is the isoperimetric profile of $M$. Then the symmetrization $u^{*_w}_{D}$ is bounded from above by
$$
u^{*_w}_{D}\leq \int_r^{s(D)} \Psi_{\text{req}}(t) \frac{\displaystyle\int_0^{t}f^*(s)w^{n-1}(s)ds}{w^{n-1}(t)} dt
$$
\end{theorem}
\begin{proof}
It is straightforward from inequality \eqref{maineq} in Theorem \ref{MainTheorem}.

\end{proof}

As we have mentioned in the general description of this Section we did above, when $\Psi_{\text{req}}$ is constant in Theorem \ref{MainTheoremg}, we obtain the following Talenti type theorem:  

\begin{theorem}\label{TeoConstant}
 Let $(M^n,g)$, ($n \geq 2$), be a complete and non-compact Riemannian manifold such that its isoperimetric profile $I_M$ is lower semicontinuous. Let us suppose that $M$ admits a generalized isoperimetric inequality with respect $M_w$ in the sense that, given $D\subset M$ an open precompact domain of $M$ with non-empty and smooth boundary, we have
$$
I_M({\rm vol}(B_t^w))\geq C \cdot {\rm vol}(S^w_t) \,\,\forall t \in (0,s(D)]
$$
\noindent where $I_M$ is the isoperimetric profile function of $M$.

Then, given $u_D \in W^{2,2}(D)$ the solution of 
$$\Delta_g u =- f \quad \text{in } D$$
\noindent with $f \in L^2(D)$ and $f>0\,\,\text{a.e. in}\,\,\, D$, we have

$$
u^{*_w}_{D}\leq \frac{1}{C^2}v^w,
$$
with $v^w$ the solution to the symmetrized problem
 $$\left\lbrace
 \begin{aligned}
     \Delta^{M_w}v+ f^*=&0,\quad{\rm on}\quad B^w_{s(D)},\\
     v=&0\quad{\rm on}\quad  S^w_{s(D)}.
 \end{aligned}\right.
$$
\end{theorem}
\begin{proof}

Taking into account that, given $D\subset M$ an open precompact domain of $M$ with non-empty and smooth boundary, the isoperimetric condition 
$$
I_M({\rm vol}(B_t^w))\geq C \cdot {\rm vol}(S^w_t),
$$ holds, for some fixed constant $C>0$, then we conclude, choosing the constant function
$$
\Psi_{\text{req}}(t)=\frac{1}{C^2}
$$
\noindent that $M$ satisfies the hypotheses of Theorem \ref{MainTheoremg} in relation with the constant function $\frac{1}{C^2}$ and model space $M_w$.

Hence, applying the theorem, we have 
$$
u^{*_w}_{D}\leq v_{\frac{1}{c^2}}^w,
$$
 with now $v_{\frac{1}{c^2}}^w$ being the solution of the $\Psi_{\text{req}}$-modified symmetrized problem,
 $$\left\lbrace
 \begin{aligned}
     \Delta^{M_w}v+\frac{1}{C^2}\cdot f^*=&0,\quad{\rm on}\quad B^w_{s(D)},\\
     v=&0\quad{\rm on}\quad S^w_{s(D)},
 \end{aligned}\right.
$$
But, since $v_{\frac{1}{C^2}}^w$ is given by the function 
\begin{equation*}
\begin{aligned}
v_{\frac{1}{C^2}}^w(r)&=\int_r^{s(D)}\frac{\frac{1}{C^2}\displaystyle\int_0^tf^* (s)w^{n-1}(s)ds}{w^{n-1}(t)}dt\\&= \frac{1}{C^2}\int_r^{s(D)}\frac{\displaystyle\int_0^tf^* (s)w^{n-1}(s)ds}{w^{n-1}(t)}dt=\frac{1}{C^2}v^w.
\end{aligned}
\end{equation*}
the theorem is proved.
\end{proof}

\begin{remark}[McDonald's generalized isoperimetric conditions]\

\begin{enumerate}
\item The isoperimetric assumption in above theorem \ref{TeoConstant} is equivalent to say that the isoperimetry of $M$ is {\em $M_w$-tamed} by the adaptability function $\Psi_{\text{req}}=\frac{1}{C^2}$.

\item With Theorem \ref{TeoConstant} we extend theorem \ref{mcresult} in \cite{Mc} in the following way: the  \emph{space-form isoperimetric condition} satisfied by the manifold in Theorem \ref{mcresult}, (that every domain $D$ in $M$ must have a boundary measure at least as large as the corresponding boundary measure of a geodesic ball with the same volume in $M_{\omega_{b}}$) is a particular case of the isoperimetric assumption in Theorem \ref{TeoConstant}, namely, that there exist a positive constant $C>0$ such that  for any precompact domain with smooth boundary $D\subset M$ we have that 
    \begin{equation}
\Vol(\partial D )\geq C \, \Vol(\partial B^w_{s(D)})        
    \end{equation}    
    where $B^w_{s(D)}\subset M_w$ is the symmetrization of $D$ in $M_w$, namely, the geodesic ball centered at $o_w$ such that $\Vol(B^w_{s(D)})=\Vol(D)$.
    Note that McDonald's space-form isoperimetric condition is a particular case of our hypothesis when $C=1$, so Theorem \ref{mcresult} in \cite{Mc} is a direct consequence of our Theorem \ref{TeoConstant}.
    \item Let us observe too that isoperimetric hypothesis in Theorem \ref{TeoConstant} can be reformulated as the inequality, (given the constant $C>0$) between the profile functions
$$
I_M\geq C\, I_{M_w},
$$
\noindent assuming moreover that the geodesic balls in $M_w$ are isoperimetric regions, namely, $$\Vol(S^{w}_t)=I_{M_{w}}(\Vol(B^{w}_t)) \,\,\forall t$$
 \end{enumerate}

\end{remark}

\subsection{Positive isoperimetric constants and Euclidean symmetrizations.}\label{eucmodel}\

As we have said in the Introduction, we are going to stablish Talenti-type inequalities in a broader  context that the one given by Theorems A and B, giving a unified treatment of these results. In order to do that, we start by presenting the $\nu$-isoperimetric constants on a Riemannian manifold, which plays a key r\^ole in our  hypothesis, as we can find defined in \cite{Cha3} and \cite{Cha1}:
	
	\begin{definition}
	Let $(M,g)$ be an $n$-dimensional Riemannian manifold, $n \geq 2$, complete and non-compact. For each $\nu \in (1,\infty)$, define the {\em $\nu$-isoperimetric constant} of $M$, $\I_{\nu}(M)$, to be the infimum
	$$\I_{\nu}(M)=\Inf_{D}\frac{\Vol(\partial D)}{\Vol(D)^{1-\frac{1}{\nu}}}$$
	\noindent where $D$ varies over open domains of $M$ possessing compact closure and smooth boundary.
	
	For $\nu=\infty$, we define the {\em Cheeger's constant}, $\I_{\infty}(M)$, by
	$$\I_{\infty}(M)= \Inf_{D}\frac{\Vol(\partial D)}{\Vol(D)}$$
	\noindent where $D$ varies over open domains of $M$ possessing compact closure and smooth boundary.
\end{definition}

Then, the main Talenti-type comparison in this subsection is given by the following

\begin{theorem}\label{talenti2}
Let $(M^n,g)$, ($n \geq 2$), be a complete and non-compact Riemannian manifold such that its isoperimetric profile $I_M$ is lower semicontinuous and such that $\I_n(M) >0$.  Let $u_D \in W^{2,2}(D)$ the solution of 
$$\Delta_g u =- f \quad \text{in } D$$
\noindent with $f \in L^2(D)$ and $f>0\,\,\text{a.e. in}\,\,\, D$.

Then  we obtain the following Talenti type inequality by using as a model of comparison the Euclidean space $\mathbb{R}^n$
    $$
u^{*_{w_{0}}}_{D}\leq \left(\frac{\I_{n}(\erre^n)}{\I_n(M)}\right)^2v^{w_{0}},
    $$
    with $v^{w_{0}}$ the solution to the symmetrized problem in $\erre^n$
 $$\left\lbrace
 \begin{aligned}
     \Delta^{M_{w_{0}}}v+ f^*=&0,\quad{\rm on}\quad B^{w_{0}}_{s(D)},\\
     v=&0\quad{\rm on}\quad S^{w_{0}}_{s(D)}.
 \end{aligned}\right.
$$
\end{theorem}
\begin{proof}
We are going to apply Theorem \ref{TeoConstant}, using as a model space $M_w=\erre^n$, ($w=w_0$), when we assume that $\I_n(M) >0$. To do that, we need the following result, where it is described  the relationship between the isoperimetric profile and the $\nu$-isoperimetric  constants.
	
\begin{lemma}\label{isopprofsobolevct1}
Let $(M,g)$ be an $n$-dimensional Riemannian manifold, complete and non-compact, $n \geq 2$.
Then, given $\nu \geq n$,
\begin{equation}\label{isoprofilSobolev1}
I_M(v) \geq \I_{\nu}(M) v^{1-\frac{1}{\nu}}\,\,\,\,\forall v \in [0,\Vol(M)]
\end{equation}

As a consequence, 

\begin{equation}\label{isoprofilSobolev2}
I_M(\Vol(B^w_t)) \geq \I_{\nu}(M) \big(\Vol(B^w_t)\big)^{1-\frac{1}{\nu}}
\end{equation}

\noindent If $M=\erre^n$, then $I_{\erre^n}(v)=\I_n(\erre^n) v^{1-\frac{1}{n}}$, with $\I_n(\erre^n)=n \k_n^{1/n} \geq \I_n(M)$
\medskip

Moreover, $\I_n(M)=\I_n(\erre^n)$ is equivalent to $M$ satisfies the {\em classical isoperimetric inequality}.

\end{lemma}
\begin{proof}\

Let us consider  a fixed $\nu \in [n,\infty]$. Then, given any $v \in [0,\Vol(M)]$, let $D\subset M$ open and bounded, (compact closure and smooth boundary), such that $\Vol(D)=v$. Then,
$$\I_{\nu}(M)=\Inf\{\frac{\Vol(\partial D)}{\Vol(D)^{1-\frac{1}{\nu}}}: D \subset M,\, \overline{D}\,\text{ compact, } \, \partial D\,\text{smooth}\}\leq \frac{\Vol(\partial D)}{\Vol(D)^{1-\frac{1}{\nu}}}$$
\noindent and hence, as $\Vol(D)=v$,
$$\Vol(\partial D) \geq \I_{\nu}(M) \Vol(D)^{1-\frac{1}{\nu}}=\I_{\nu}(M) v^{1-\frac{1}{\nu}}$$
\noindent which is true for all $D$ such that $\Vol(D)=v$, so
$$I_M(v) =\Inf_{D/\Vol(D)=v}\Vol(\partial D) \geq \I_{\nu}(M) v^{1-\frac{1}{\nu}}$$
\noindent The inequality $\mathbb{I}_n(M) \leq \mathbb{I}_n(\mathbb{R}^n)$ holds naturally: by taking the limit of the isoperimetric quotient for infinitesimally small geodesic balls ($r \to 0$), the local geometry recovers the Euclidean behavior $\mathbb{I}_n(\mathbb{R}^n)$.
\end{proof}

By using $\mathbb{R}^n$, $w_0(t)=t$,  as a model of comparison when $\mathbb{I}_n(M)>0$, we have, taking into account that for the Euclidean space $\I_{n}(\erre^n)=n\k_n^{\frac{1}{n}}$, where $\k_n$ is the volume of the unit ball in $\mathbb{R}^n$, that
    \begin{equation*}
    \begin{aligned}
I_M({\rm vol}(B_t^{w_0}))&=I_M(\k_nt^n)\geq \mathbb{I}_n(M)\k_n^{1-1/n}t^{n-1}=\frac{\mathbb{I}_n(M)}{n\k_n^{1/n}}  {\rm vol}(S_t^{w_0}) \\&=\frac{\mathbb{I}_n(M)}{\I_n(\erre^n)}  {\rm vol}(S_t^{w_0}), 
\end{aligned}
\end{equation*}
and then by using Theorem \ref{TeoConstant} with $C=\frac{\mathbb{I}_n(M)}{\I_n(\erre^n)}$, and 
$$
\Psi_{\text{req}}(t)=\frac{1}{C^2}=\left(\frac{\I_{n}(\erre^n)}{\I_n(M)}\right)^2
$$
\noindent we can obtain the conclusion.
\end{proof}
\begin{remark}     In particular, if $(M,g)$ satisfies the classical isoperimetric inequality, namely, if $\I_n(M) = \I_n(\erre^n)=n\k_n^{\frac{1}{n}}>0$, then the multiplicative constant is just $1$ and we obtain the classical Talenti inequality
    $$
u^{*_{w_{0}}}_{D}\leq v^{w_0}.
    $$
\end{remark}
\medskip

The above Theorem \ref{talenti2} represents a unified treatment of the Talenti type comparisons presented at the introduction, namely, Theorem \ref{mcresult}, (in its Euclidean version),  and Theorem \ref{dhresult}, besides to provide a new Talenti type result in the context of Cartan-Hadamard manifolds. 

In this way, Theorem \ref{talenti2} can be applied in two complementary geometrical contexts, with this complementarity given by the sign of the curvature of the manifold $M$: by one hand, for Cartan-Hadamard manifolds and by the other, for complete manifolds with non-negative Ricci curvature and positive asymptotic volume ratio. In both cases the hypotheses on the curvature determine a behavior of the isoperimetry of the domains in the manifold $M$ that implies eventually the fulfillment of the hypothesis  in Theorem \ref{talenti2}, namely, that the isoperimetric profile function $I_M$ is lower semicontinuous and that the isoperimetric constant $\I_n(M) >0$. 

The continuity of the isoperimetric profile function $I_M$ is proved in \cite{R}, Theorem 4.16, assuming the existence of a $C^\infty$ strictly convex Lipschitz continuous exhaustion function defined on $M$. As a consequence, it is proved in Theorem 4.17 in \cite{R} that the isoperimetric profile $I_M$ of a Cartan-Hadamard manifold is continuous and non-decreasing. 

Concerning the complete and non-compact Riemannian manifolds with non-negative Ricci curvature and positive asymptotic volume ratio, the continuity of its isoperimetric profile $I_M$ is deduced using Bishop-Gromov comparison Theorem and applying Theorem 2 of \cite{MN}.


We are going to start with the Cartan-Hadamard manifolds. Its isoperimetric behavior is described in the following theorem, which encapsulates the core results of various authors.

\begin{theorem}\label{prop2}(see \cite{HS}, \cite{We}, \cite{Klein}, \cite{Cro},\cite{Y}, \cite{BR})
Let $(M^n,g)$ be a Cartan-Hadamard manifold, such that  $K_M \leq b \leq  0$. Then
\begin{enumerate}

\item If $M$ is a Cartan-Hadamard manifold such that  $K_M \leq b \leq  0$ and $M \neq \erre^n$, with $n >4$, then $$0 < \bar \s(n) < \I_n(M) \leq \I_n(\erre^n)$$
\noindent where $0<\bar\s(n) < \I_n(\erre^n)$ is the Hoffman-Spruck's constant.

\item If $M=\erre^n$, for all $n \in \ene$ or $(M^n,g)$ with $n=2,3,4$ is a Cartan-Hadamard manifold, such that  $K_M \leq b \leq  0$ and $M \neq \erre^n$, then we have 
$$0 < \bar \s(n) <\I_n(M) =\I_n(\erre^n)$$
so the classical isoperimetric inequality is satisfied in these cases.


\end{enumerate}
\end{theorem}
    
Hence, as a consequence of Theorem \ref{prop2},  $\I_n(M) >0$ for the Cartan-Hadamard manifolds and we can state
\begin{theorem}\label{corTalHad}
    Let $(M^n,g)$ be a Cartan-Hadamard manifold, such that  $K_M \leq b \leq  0$. 		
	Then
	\begin{equation}\label{eqcortalch3}
	u_D^{*_{\omega_{0}}} \leq \bigg(\frac{\I_n(\erre^n)}{\I_n(M)}\bigg)^2v^{\omega_{0}}_{s_{\omega_{0}}(D)}(r)
		\end{equation}
		
		In particular, if $(M,g)$ satisfies the classical isoperimetric inequality, namely, if $\I_n(M) = \I_n(\erre^n)=n\k_n^{\frac{1}{n}}>0$, then 
		\begin{equation}\label{eqcortalch4}
	u_D^{*_{\omega_{0}}} \leq  v^{\omega_{0}}_{s_{\omega_{0}}(D)}(s).	
		\end{equation}
\end{theorem}
\begin{proof}
We apply directly Theorem \ref{talenti2}, thanks to the fact that, by theorem \ref{prop2}, we have that $\I_n(M) >\bar\s(n)>0$, being $0<\bar\s(n) \leq \I_n(\erre^n)$ the Hoffman-Spruck's constant. On the other hand, and as we have previously mentioned, the continuity of the  isoperimetric profile function $I_M$ is proved in \cite{R}, Theorem 4.17.
\end{proof}
\begin{remark}
Note that when $M$ is a Cartan-Hadamard manifold with $n=2,3 \,\,\text{or}\,\, 4$, then $M$ satisfies the classical isoperimetric inequality, namely,  a McDonald's isoperimetric condition with comparison space form $M_{w_{0}}=\erre^n$, and then Talenti's comparison \eqref{eqcortalch4} is proved in Theorem \ref{mcresult} in \cite{Mc}.  Therefore, inequality \eqref{eqcortalch3} is a new Talenti type inequality satisfied for the Cartan-Hadamard manifolds with dimension $n \geq 5$. 
\end{remark}

Complementary to the curvature hypotheses in Theorem \ref{prop2}, another geometric context where $\I_n(M)>0$ holds is given by manifolds with non-negative Ricci curvature and controlled {\em asymptotic volume ratio}, a notion that we introduce below:

 \begin{definition}[See \cite{Bre} and \cite{Cha3}]
The {\em asymptotic volume ratio} of a Riemannian manifold $(M,g)$, defined as $\theta:=\lim_{r \to \infty} \frac{\Vol(B^M_r(p))}{\Vol(B^{w_{0},n}_r)}$, does exist and it is $0 \leq \theta \leq 1$, by the Bishop-Gromov relative volume comparison theorem. Moreover, does not depend on the choice of $p \in M$. 
\end{definition}

We can state the following Talenti type comparison, established in \cite{DH}:
\begin{theorem}[see \cite{DH}]\label{talenti3}
    Let $(M^n,g)$ be a complete Riemannian manifold, such that $Ricc_M \geq 0$ and $\theta:=\lim_{r \to \infty} \frac{\Vol(B^M_r)}{\Vol(B^{w_{0},n}_r)} >0$. 
	
	Then, 
	
	\begin{equation}\label{eqcortalch5}
	u_D^{*_{\omega_{0}}} \leq \frac{1}{\theta^{\frac{2}{n}}} v^{\omega_{0}}_{s_{\omega_{0}}(D)}(r)	
		\end{equation}
		
		Equality in inequality (\ref{eqcortalch5}) for some domain $D$ implies that  $\theta=1$ and that $M$ is isometric to $\erre^n$ and that $D$ is isometric to the Euclidean ball $B^{w_{0},n}_{s_{\omega_{0}}(D)}$.
\end{theorem}
\begin{proof}
We have noticed already that , when $M$ is complete and non-compact, and it has non-negative Ricci curvature and positive asymptotic volume ratio, the isoperimetric profile of $M$ is continous, (\cite{MN}). Moreover, $\I_n(M) >0$ thanks to the following 

\begin{lemma}\label{comp}
Let $(M^n,g)$ be a complete Riemannian manifold, such that $Ricc_M \geq 0$ and $\theta:=\lim_{r \to \infty} \frac{\Vol(B^M_r)}{\Vol(B^{w_{0},n}_r)} >0$. Then
$$\I_n(M)=n\k_n^{\frac{1}{n}}\theta^{\frac{1}{n}}=\I_n(\erre^n) \theta^{\frac{1}{n}}> 0$$
\noindent where $\k_n:=\Vol(B^{w_{0},n}_1)$.
\end{lemma}
\begin{proof}

Let us consider a bounded domain $D \subseteq M$, with smooth boundary $\partial D$. Applying Brendle's isoperimetric inequality, (see \cite{Bre}), in the context given by the hypotheses satisfied by $M$, we have that
\begin{equation}
\frac{\Vol(\partial D)}{\big(\Vol(D)\big)^{\frac{n-1}{n}}}\geq n \k_{n}^{\frac{1}{n}}\theta^{\frac{1}{n}}
\end{equation}
\noindent so, taking the infimum of these quantities when $D$ ranges among the bounded domains with smooth boundary in $M$, we obtain
$$\I_n(M) \geq n \k_{n}^{\frac{1}{n}}\theta^{\frac{1}{n}}> 0$$

On the other hand, we have 
$$\I_n(M) \leq n \k_{n}^{\frac{1}{n}}\theta^{\frac{1}{n}}$$

To see this, and as $Ricc_M \geq 0$, we can apply Bishop-Gromov relative volume comparison theorem, (see \cite{Cha3}), in order to have that the function
$f(r)=\frac{\Vol(B^M_r)}{\Vol(B^{w_{0},n}_r)}$ is non-increasing, so
$$f'(r)=\frac{\Vol(S^M_r)}{\Vol(B^{w_{0},n}_r)}-\frac{\Vol(B^M_r)}{\Vol(B^{w_{0},n}_r)}\frac{\Vol(S^{w_{0},n-1}_r)}{\Vol(B^{w_{0},n}_r)} \leq 0 $$

\noindent Then, it is straightforward to see, using inequality above, that
\begin{equation}
\begin{aligned}
\I_n(M) &\leq \lim_{r \to \infty} \frac{\Vol(S^M_r)}{(\Vol(B^{M}_r))^{\frac{n-1}{n}}} \\&\leq \lim_{r \to \infty} \frac{\Vol(S^M_r)}{(\Vol(B^{w_{0},n}_r))^{\frac{n-1}{n}}}\big(\frac{\Vol(B^{w_{0},n}_r)}{\Vol(B^{M}_r)}\big)^{\frac{n-1}{n}}
= n \k_{n}^{\frac{1}{n}}\theta^{\frac{1}{n}}
 \end{aligned}
 \end{equation}
\end{proof}
Then, we apply directly Theorem \ref{talenti2}, as in Corollary \ref{corTalHad}. The equality assertion follows directly from the equality assertion in Brendle's isoperimetric inequality.

\end{proof}
\subsection{Talenti's type inequalities in Cartan-Hadamard manifolds and Hyperbolic symmetrizations.}\label{hypmodel}\

As we have seen in Theorem \ref{corTalHad}, since a Cartan-Hadamard manifold has positive isoperimetric constant $\I_n(M) >\bar\s(n)>0$, being $\bar\s(n)$, with $0<\bar\s(n)<\I_n(M) \leq \I_n(\erre^n)$ the Hoffman-Spruck's constant, we can obtain an inequality of Talenti-type, 
$$u_D^{*_{\omega_{0}}} \leq \bigg(\frac{\I_n(\erre^n)}{\I_n(M)}\bigg)^2v^{\omega_{0}}_{s_{\omega_{0}}(D)}(r)$$
\noindent  applying Theorem \ref{TeoConstant}, with modifying function $\Psi_{\text{req}}(t)=\frac{1}{C^2}=\big(\frac{\I_n((M)}{\I_n(\erre^n}\big)^2$ and the Euclidean space $\erre^n$ as a model space of symmetrization.

On the other hand, when $M^n$ is a Cartan-Hadamard manifold with dimension $n=2\,\, \text{or}\,\,3$, it has been proved in \cite{Bol} and \cite{Klein} respectively, that $M$ satisfies an isoperimetric condition with comparison space $\Han$, so, applying directly Theorem A in \cite{Mc}, we have in these cases  Talenti's  comparison
$$u_D^{*_{\omega_{b}}} \leq v^{\omega_{b}}_{s_{\omega_{b}}(D)}(r)$$

In this last subsection, we are going to stablish an alternative Talenti-type comparison theorem for Cartan-Hadamard manifolds using  the hyperbolic space as a model space of symmetrization, which holds for any dimension. To achieve this, we employ a non-constant modifying function $\Psi_{\text{req}}$  tailored to the behavior of the isoperimetric profile of such manifolds.

The following classical result is useful to describe this behavior:

\begin{theorem}[S.T. Yau \cite{Y}, see too \cite{Cha3}] \label{prop3}
Let $(M,g)$ be a Cartan-Hadamard manifold, namely, a complete and simply connected manifold with sectional curvatures $K_M \leq b <0$. Then
\begin{equation}\label{Cheeger1} \I_\infty(\Han)=(n-1)\sqrt{-b}\end{equation}
\begin{equation}\label{Cheeger2}\I_\infty(M) \geq (n-1)\sqrt{-b}=\I_\infty(\Han)\end{equation}
\end{theorem}

Hence, the isoperimetric profile of a Cartan-Hadamard manifold is bounded below in the following way:

\begin{proposition}\label{profileineq}
Let $(M^n,g)$ be a Cartan-Hadamard manifold, such that  $K_M \leq b <  0$. Then
$$
I_M(v)\geq h(v):=\left\lbrace
\begin{array}{ccc}
    \overline{\s}(n) v^{1-1/n} & {\rm if} & v\leq \left(\frac{\overline{\s}(n)}{(n-1)\sqrt{-b}}\right)^n,\\
     (n-1)\sqrt{-b}\, v&{\rm if} & v> \left(\frac{\overline{\s}(n)}{(n-1)\sqrt{-b}}\right)^n.
\end{array}
\right.
$$
\end{proposition}
\begin{proof}
We use Theorem \ref{prop3} and Lemma \ref{isopprofsobolevct1}.
\end{proof}

    Now, we have the following Talenti-type inequality for Cartan-Hadamard manifolds, using as a model of symmetrization the Hyperbolic space.
     \begin{theorem}\label{talenti4}
 Let $(M^n,g)$ be a Cartan-Hadamard manifold, such that  $K_M \leq b <  0$. Then we obtain the following Talenti type inequality by using as a model of comparison the Hyperbolic space $\Han$:
 \begin{equation}
u^{*_{\omega_{b}}}_{D}(r) \leq \int_r^{s(D)} \Psi_{\text{req}}(r) \frac{\displaystyle\int_0^{t}f^*(s)w_{b}^{n-1}(s)ds}{w_{b}^{n-1}(t)} dt \leq  K_{\max} v^{\omega_{b}}_{s_{\omega_{b}}(D)}(r)
\end{equation}
where $v^{\omega_{b}}_{s_{\omega_{b}}(D)}$ is the solution to the symmetrized problem \eqref{poisson5}, with model space $\Han$, and $ \Psi_{\text{req}}$ is the test function defined as
\[
        \Psi_{\text{req}}(r) := \left( \frac{\Vol(S^{\omega_{b}}_{r})}{h(\Vol(B^{\omega_{b}}_{r}))} \right)^2 
        \] \end{theorem}
 \begin{proof}
 
    Based on the definition of the function $h$ in Proposition \ref{profileineq}, let us define the  adaptability function $\Psi_{\text{req}}$ as
      \[
        \Psi_{\text{req}}(r) := \left( \frac{\Vol(S^{\omega_{b}}_{r})}{h(\Vol(B^{\omega_{b}}_{r}))} \right)^2 
        \]

    Based too on the definition of the function $h$, we define the {\em critical volume $v_c$} as  the exact threshold where both lower functional bounds used to define the function $h$ intersect, namely
    \[
    v_c = \left(\frac{\bar{s}(n)}{(n-1)\sqrt{-b}}\right)^n
    \]
    
   \noindent and we define the {\em transition radius $r^*$} as the radius of the geodesic ball in the hyperbolic model space associated with this critical volume, namely:
    \[
    \Vol(B^{\omega_{b}}_{r^*}) = v_c
    \]

   With these notions in hand, the properties of the  adaptability function $\Psi_{\text{req}}$ are summarized in the following
 
 \begin{lemma}\label{testf}
The test function $ \Psi_{\text{req}}$ satisfies the following properties:
        \begin{enumerate}
     \item It is strictly \emph{increasing} on $(0, r^*)$.
      \item It is strictly \emph{decreasing} on $(r^*, \infty)$ toward $1$.
     \item Reaches its global maximum $\Psi_{\text{req}}(r^*)=K_{\max} > 1$ exactly at the transition radius $r = r^*$.
     \item It satisfies the inequality
      \[
        \Psi_{\text{req}}(r) \geq \left( \frac{\Vol(S^{\omega_{b}}_{r})}{I_M(\Vol(B^{\omega_{b}}_{r}))} \right)^2 
        \]
        \end{enumerate}
    \end{lemma}
    \begin{proof}
    It is straightforward, using Proposition \ref{profileineq} and the definitions of critical volume $v_c$ and ransition radius $r^*$.
    \end{proof}
    Now, the proof of the Theorem it is straightforward, using Theorem \ref{MainTheorem}, the  adaptability function $\Psi_{\text{req}}$ and Lemma \ref{testf}.
        \end{proof}

\section{Applications}\

This section is devoted to present a series of direct applications of the Talenti-type inequalities established in above sections. It has two parts: in the first, we shall study Faber-Krahn inequalities and in the second, we shall obtain bounds for the Poisson hierarchy and the  $L^1$- moments spectrum of a domain in a manifold which satisfies a generalized isoperimetric condition, i.e. a manifold with $M_w$-tamed isoperimetry by the adaptability function $\Psi_{\text{req}}=\frac{1}{C^2}$.
\subsection{Applications I: Faber-Krahn inequalities}\label{sub1}\

  
  \bigskip
  This Subsection is divided into two parts. In the first, subsection \ref{subsub1}, we present a general Faber-Krahn inequality for Riemannian manifolds with $M_w$-tamed isoperimetry by an adaptability function $\Psi_{\text{req}}$, Theorem \ref{generalFK}. This theorem is merely a version of the classical Faber-Krahn inequality, stated using our assumption of $M_w$-tamed isoperimetry, (and hence, without characterization of the equality case), and we have stated and proved it for the sake of completeness, because it serves as a way to adapt to our setting McDonald's isoperimetric condition  in Theorem A in order to derive this result from our Theorem \ref{MainTheorem} and finally, with the purpose of illustrate how to derive the comparison among the first Dirichlet eigenvalues using Talenti inequalities, (in this case, from Theorem \ref{MainTheorem}, with a generic adaptability function $\Psi_{\text{req}}$, which is bounded by a finite constant). 
  
  In the second part, subsection \ref{subsub2}, we use the same technique, but using now the adaptability function in Theorem \ref{talenti2}, $\Psi_{\text{req}}=\left(\frac{\I_{n}(\erre^n)}{\I_n(M)}\right)^2$, to obtain Theorem \ref{eigencompth1}, a Faber-Krahn inequality for complete and non-compact manifolds with $\I_n(M) >0$. This theorem has several corollaries. The first of them is Corollary \ref{fbk1}, a new version for complete and non-compact manifolds with $\I_n(M) >0$ of the classical Faber-Krahn inequality proved by P. Berard and D. Meyer in \cite{BerMe} for closed manifolds with positive Ricci curvature, (as a generalization of the classical Faber-Krahn inequality stated for domains in $\erre^n$, such as we can find in \cite{Cha1}). Finally, we present in Corollaries \ref{eigencor1} and \ref{eigencor2}, (and as a direct consequence of our Theorem \ref{eigencompth1}), lower bounds for the first Dirichlet eigenvalue of a domain in a Cartan-Hadamard manifold and in a complete Riemannian manifold with non-negative Ricci curvature and positive volume ratio, respectively.
  
  In the second part, we obtain a Faber-Krahn inequality for Cartan-Hadamard manifolds as a direct consequence of the Theorem \ref{generalFK}, with a determinated adaptability function $\Psi_{\text{req}}$, given by Theorem \ref{talenti4} in Section 4 and comparing with the first eigenvalue of a geodesic ball in $\Han$. As we have mentioned in above Section, using the techniques applied, we have not been able to go further in characterizing the case of equality with the bound than what has been achieved in the known literature.

  \subsubsection{ {\bf Faber-Krahn inequalities using as a model a general rotationally symmetric manifold $M_\omega$}}\label{subsub1}\
  
  \medskip 
  
  Let $(M,g)$ be a Riemannian manifold, and let $D \subseteq M$ an open and bounded domain, with smooth boundary $\partial D$. We consider in this setting the Dirichlet eigenvalue problem posed on the domain $D$. The first eigenvalue $\lambda_{1}(D)$ of the Laplacian for the Dirichlet problem on $D$ is the smallest $\lambda \in \mathbb{R}$ such that there exists a non trivial associated eigenfunction $\phi$ satisfying

$$
\left\{
	\begin{array}{rcll}
		\Delta\phi&=-\lambda\phi,&\text{ on }&D,\\
		\phi &=0,&\text{ on }&\partial D,
	\end{array}
\right.
$$
	
\noindent where $\Delta$ is the Laplacian operator with respect to the metric tensor $g$ of the manifold.

Our first result in this section is the following

\begin{theorem}\label{generalFK}
  Let $(M,g)$ be a complete non-compact Riemannian manifold such that its isoperimetric profile function $I_M$ is lower semicontinuous. Let $D\subset M$ be an open precompact domain of $M$ with non-empty and smooth boundary. Let $M_w$ a model space. Let $B^w_{s(D)}$ be the geodesic ball of radius $s(D)$ centered at the center of $M_w$ such that ${\rm Vol}(D)={\rm Vol}(B^w_{s(D)})$.  Let us suppose that there exists a measurable function $\Psi_{\text{req}}:[0,\, {\rm vol}(D)]\to \mathbb{R^+}$ such that $K=\Sup_{[0,\, {\rm vol}(D)]}\Psi_{\text{req}} < \infty$ and
$$
\left(\frac{{\rm vol}\left(S^w_r\right)}{I_M({\rm vol}\left(B^w_r)\right)}\right)^2\leq \Psi_{\text{req}}(r) \leq K, \quad r\in[0,s(D)],
$$
where $I_M$ is the isoperimetric profile of $M$. Then
$$
\lambda_{1}(D)\geq \frac{1}{K} \lambda_1(B^w_{s(D)}).
$$
\end{theorem}

  \begin{proof}
  We start considering the Poisson problem in $D \subseteq M$:
  \begin{equation}\label{eigen1}
		\begin{split}
			\Delta^M u+\lambda_1(D) u & =0,\,\text{ on }D,\\
			u\lvert_{\partial D} & = 0,
		\end{split}
	\end{equation}

	\noindent We denote as $u_D$ the solution of \eqref{eigen1} and let us consider the corresponding $K$-modified symmetrized problem in $M_w$
	\begin{equation}\label{eigen2}
		\begin{split}
			\Delta^{M_w} v+ K \lambda_1(D) u_D^* & =0,\,\text{ on }B^{w}_{s(D)},\\
			v\lvert_{S^{w}_{s(D)}} & = 0,
		\end{split}
	\end{equation}
	\noindent with solution $v^{w}_{K, s(D)}=Kv^{w}_{s(D)}$, being $v^{w}_{s(D)}$ the solution of
	
	\begin{equation}\label{eigen3}
		\begin{split}
			\Delta^{M_w} v+  \lambda_1(D) u_D^* & =0,\,\text{ on }B^{w}_{s(D)},\\
			v\lvert_{S^{w}_{s(D)}} & = 0,
		\end{split}
	\end{equation}
	
	We apply now Theorem \ref{MainTheorem} to obtain the comparison
	$$u_D^{*_w} \leq  v^{w}_{K, s(D)}=Kv^{w}_{s(D)}$$
	\noindent and hence
	\begin{equation}\label{4eq1}
\int_{B^w_{s(D)}}u_D^{*_w} v^w_{K,s(D)}d\sigma \leq\int_{B^{w}_{s(D)}} \big(v^w_{K,s(D)} \big)^2d\sigma
\end{equation}
	
	On the other hand, we have, (as $\Delta^{M_{w}}v^w_{K,s(D)}=-K\lambda_1(D)u_D^{*_w}$),
	\begin{equation}\label{4eq2}
v^w_{K,s(D)}\Delta^{M_w}v^w_{K,s(D)}=-K\lambda_1(D)v^w_{K,s(D)}u_D^{*_w}
\end{equation}
\noindent so 

  \begin{equation}\label{4eq3}
\int_{B^w_{s(D)}}v^w_{K,s(D)}\Delta^{M_w}v^w_{K,s(D)}d\sigma=-\lambda_1(D)\int_{B^w_{s(D)}}K\, v^w_{K,s(D)}u_D^*d\sigma
\end{equation}

Then, using  equality \eqref{4eq3}, Green's formula, ($v^w_{K,s(D)}$ is smooth in $B^w_{s(D)}$), inequality \eqref{4eq1} and Rayleigh's formula,

\begin{equation}\label{4eq4}
\begin{aligned}
\lambda_1(D)&=-\frac{\int_{B^w_{s(D)}}v^w_{K,s(D)}\Delta^{M_w}v^w_{K,s(D)}d\sigma}
{\int_{B^w_{s(D)}}K\, v^w_{K,s(D)}u_D^{*_w}d\sigma}
=\frac{\int_{B^w_{s(D)}}\Vert \nabla v^w_{K,s(D)}\Vert^2d\sigma}{\int_{B^w_{s(D)}}K\,v^w_{K,s(D)}u_D^{*_w}d\sigma}
\\& \geq \frac{\int_{B^w_{s(D)}}\Vert \nabla v^w_{K,s(D)}\Vert^2d\sigma}{K\int_{B^w_{s(D)}} \big(v^w_{K,s(D)} \big)^2d\sigma}\geq\frac{1}{K} \lambda_1(B^w_{s(D)})
\end{aligned}
\end{equation}

\end{proof}

We have the following corollaries of the above theorem:

\begin{corollary}\label{FKprofile}
Suppose that $M$ satisfies the hpotheses of Theorem \ref{generalFK} and morevover, that admits a generalized isoperimetric inequality with respect $M_w$ in the sense that
$$
I_M({\rm vol}(B_t^w))\geq C \cdot {\rm vol}(S^w_t).
$$  
Then,
$$
\lambda_{1}(D)\geq C^2\lambda_1(B^w_{s(D)}),
$$
for any precompact domain $D$ with smooth boundary.
\end{corollary}
\begin{proof}
If $M$ admits a generalized isoperimetric inequality with respect $M_w$ in the sense that
$$
I_M({\rm vol}(B_t^w))\geq C \cdot {\rm vol}(S^w_t),
$$
then we can apply Theorem \ref{generalFK} using the constant function
$$
\Psi_{\text{req}}(t)=\frac{1}{C^2}
$$
\end{proof}

Another corollary comes from Theorem \ref{talenti4}, using the choice of the function $\Psi_{\text{req}}$ done in such theorem and using exactly the same arguments than above

\begin{corollary}\label{hypFK}
 Let $(M^n,g)$ be a a Cartan-Hadamard manifold such that $K_M\leq b< 0$. Let $D \subseteq M$ an open and bounded domain, with smooth boundary $\partial D$. 		
	
	Then 
	\begin{equation}\label{eigencomp1}
	\lambda_1(D) >  \frac{1}{K_{max}}\lambda_1(B^{\omega_b}_{s(D)})
	\end{equation}
	
	\noindent where $B^{\omega_{b}}_{s(D)}$ is the symmetrization of $D$ in $(\Han, g_{w_{b}})$, and $K_{max} >1$ is the maximum of the adaptability function $\Psi_{\text{req}}$ defined in Theorem \ref{talenti4}.
\end{corollary}
\begin{remark}
Unlike the classical McKean's inequality---which yields a global constant bound depending only on the curvature---our estimate is volume-dependent. For small domains, where McKean's bound underestimates the eigenvalue, our theorem captures the correct Euclidean asymptotic behavior ($\lambda_1 \to \infty$).
\end{remark}

\subsubsection{{\bf Faber-Krahn inequalities using as a model the Euclidean space}}\label{subsub2}\
\medskip

As a consequence of Talenti-type inequality established in Theorem \ref{talenti2}, we can state the following result: 

  \begin{theorem}\label{eigencompth1}
  Let $(M^n,g)$ be a complete Riemannian manifold, ($n \geq 2$), such that  its isoperimetric profile function $I_M$ is lower semicontinuous and that $\I_n(M)>0$. Let $D \subseteq M$ an open and bounded domain, with smooth boundary $\partial D$. 		
	
	Then 
	\begin{equation}\label{eigencomp1.1}
	\lambda_1(D) \geq \bigg(\frac{\I_n(M)}{\I_n(\erre^n)}\bigg)^2\lambda_1(B^{w_0}_{s(D)})
	\end{equation}
	
	\noindent where $B^{w_{0}}_{s(D)}$ is the symmetrization of $D$ in $(\erre^n, g_{w_{0}})$.
	
	In particular, if $(M,g)$ satisfies the classical isoperimetric inequality, namely, if $\I_n(M) = \I_n(\erre^n)=n\k_n^{\frac{1}{n}}>0$, then 
  \begin{equation}\label{eigencomp2}
	\lambda_1(D) \geq \lambda_1(B^{w_0}_{s(D)})
	\end{equation}
	
  \end{theorem}
  \begin{proof}
  Use the same argument than in the proof of Theorem \ref{generalFK}, but using now the inequality showed in Theorem \ref{talenti2}.
   \end{proof}
   

As a corollary of this Theorem, we have, in first place, the following result, which is a version of the classical  Faber-Krahn inequality for domains in a complete and non-compact Riemannian manifold with $\I_n(M)>0$, (see \cite{BerMe} and \cite{Cha1} equation (12) of chapter IV, for the same inequality, in this case, in the closed setting, and in $\erre^n$, respectively).

\begin{corollary}\label{fbk1}
Let $(M^n,g)$ be a complete noncompact Riemannian manifold ($n \geq 2$) such that its isoperimetric profile function $I_M$ is lower semicontinuous and that  $\I_n(M)>0$. Let $D \subseteq M$ be an open and bounded domain with smooth boundary $\partial D$. 		
	
Then 
\begin{equation}\label{eigencompcor1}
\lambda_1(D)\operatorname{Vol}(D)^{\frac{2}{n}} \geq \left(\frac{\mathbf{b}\,\I_n(M)}{n}\right)^2,
\end{equation}
where $\mathbf{b}$ is the first positive zero of the Bessel function $J_{\frac{n}{2}-1}$.
\bigskip

If $\I_n(M) = \I_n(\erre^n)$, then $\lambda_1(D)\operatorname{Vol}(D)^{\frac{2}{n}} \geq \mathbf{b}^2 \kappa_n^{\frac{2}{n}}$, where $\kappa_n=\operatorname{Vol}(B^{\omega_{0}}_1)$.
\bigskip
\end{corollary}

\begin{proof}
Applying Theorem \ref{eigencompth1}, taking into account that $\lambda_1(B^{w_0}_{s(D)})=\left(\frac{\mathbf{b}}{s(D)}\right)^2$ (see \cite{Cha1}), and that $\I_n(\erre^n)=n \kappa_n^{\frac{1}{n}}$, we have
\[
\lambda_1(D) \geq \frac{(\I_n(M))^2}{(n \kappa_n^{\frac{1}{n}})^2}\,\frac{\mathbf{b}^2}{(s(D))^2}.
\]
On the other hand, since $\operatorname{Vol}(B^{w_0}_{s(D)})=\kappa_n (s(D))^n=\operatorname{Vol}(D)$, we get $s(D)=\left(\frac{\operatorname{Vol}(D)}{\kappa_n}\right)^{\frac{1}{n}}$, and therefore
\[
\lambda_1(D) \geq \frac{(\I_n(M))^2}{n^2} \frac{\mathbf{b}^2}{(\operatorname{Vol}(D))^{\frac{2}{n}}}.
\]
\end{proof}

\begin{remark}\

 In \cite{Gri2} is proved Proposition 2.4, which asserts that, in a Riemannian manifold $(M,g)$, where it is assumed that  any bounded domain $D$ with smooth boundary $\partial D$ satisfies an isoperimetric inequality 
$$\Vol(\partial D) \geq g(\Vol(D))$$	
\noindent being the function $g$ such that $\frac{g(v)}{v}$ is
a decreasing one, we have the inequality
$$\lambda_1(D) \geq \frac{1}{4}\bigg(\frac{g(\Vol(D))}{\Vol(D)}\bigg)^2$$

Now, we can apply directly Proposition 2.4, to a complete non-compact Riemannian manifold, $(M^n,g)$, ($n \geq 2$), such that $\I_n(M) >0$: taking the function $g(v):= \I_n(M) v^{1-\frac{1}{n}}$, which satisfies $\frac{g(v)}{v}$ is decreasing, we get that, given $D \subseteq M$ an open and bounded domain, with smooth boundary $\partial D$, 

$$\lambda_1(D)(\Vol(D))^{\frac{2}{n}} \geq \frac{1}{4} (\I_n(M))^2$$

Our bound improves this result, because $\left(\frac{\mathbf{b}}{n}\right)^2 \ge \frac{1}{4} \,\,\forall n \geq 2$, and, in fact, 
$$\lim_{n \to \infty} \left(\frac{\mathbf{b}}{n}\right)^2=\frac{1}{4}$$


\end{remark}

Next, we present two further corollaries of Theorem \ref{eigencompth1}, which yield the same Faber-Krahn inequality under curvature hypotheses that represent complementary contexts. Only in the second result we have the characterization of the equality case, which comes from the corresponding characterization of the equality case in Brendle's isoperimetric inequality satisfied by the Riemannian manifolds with nonnegative Ricci curvature and positive asymptotic volume ratio.

\begin{corollary}\label{eigencor1}\

Let $(M^n,g)$ be a Cartan Hadamard manifold, ($n \geq 2$), such that $sec_M \leq b \leq 0$.		
	Then, 
		\begin{equation}\label{eigencomp3}
	\lambda_1(D) \geq \bigg(\frac{\I_n(M)}{\I_n(\erre^n)}\bigg)^2\lambda_1(B^{w_0}_{s(D)})
	\end{equation}

\end{corollary}
	\begin{remark}\
	\begin{enumerate}
	\item In particular, if Cartan-Hadamard conjecture holds, namely, if  $(M,g)$ satisfies the classical isoperimetric inequality, i.e.  $\I_n(M) = \I_n(\erre^n)=n\k_n^{\frac{1}{n}}>0$, then 
  \begin{equation*}
	\lambda_1(D) \geq \lambda_1(B^{w_0}_{s(D)})
	\end{equation*}
	
	\item The bound in Corollary \ref{eigencor1}, (when $b <0$), is better than McKean's bound when
$$ \left(\frac{{\bf b}}{n} \I_n(M)\right)^2 \Vol(D)^{-\frac{2}{n}} \geq -(n-1)^2\frac{b}{4}$$ \noindent
namely,
$$\Vol(D) \leq \left(\frac{2{\bf b}\,\I_n(M)}{n(n-1)\sqrt{-b}}\right)^{n}$$
\end{enumerate}
	\end{remark}

\begin{corollary}\label{eigencor2}\

Let $(M^n,g)$ be a complete Riemannian manifold, such that $Ricc_M \geq 0$ and $\theta:=\lim_{r \to \infty} \frac{\Vol(B^M_r)}{\Vol(B^{w_{0},n}_r)} >0$. 
	
	Then, 
	 \begin{equation}\label{eigencomp5}
	\lambda_1(D) \geq \theta^{\frac{2}{n}}\lambda_1(B^{w_0}_{s(D)})
	\end{equation}
	
	Equality in inequality \eqref{eigencomp5} for some domain $D$ implies that $\theta =1$,  that $M$ is isometric to $\erre^n$ and that $D$ is isometric to the Euclidean ball $B^{w_{0},n}_{s_{\omega_{0}}(D)}$.
\end{corollary}
\begin{proof}

Let us apply Theorem \ref{eigencompth1}, knowing that, by Proposition \ref{comp}, $\I_n(M)=n \k_{n}^{\frac{1}{n}}\theta^{\frac{1}{n}}=\I_n(\erre^n)\theta^{\frac{1}{n}}>0$. Then

 \begin{equation*}
	\lambda_1(D) \geq \theta^{\frac{2}{n}}\lambda_1(B^{w_0}_{s(D)})
	\end{equation*}

Equality statement is proved in \cite{DH}, Corollary 1.2
\end{proof}
\bigskip

  \subsection{ Applications II. Lower bounds for the Poisson hierarchy and the $L^1$-Moments spectrum}\label{sub2}\
  
  
  We start defining the  Poisson hierarchy of a domain in a Riemannian manifold, (see \cite{Mc}, \cite{Mc2}, \cite{CLD}).
\begin{definition}
	Let $(M^n,g)$ be a complete Riemannian manifold and let $D\in M$ be a smooth precompact domain. We define the \emph{Poisson hierarchy for $D$} as the sequence $\{u_{k,D}\}_{k=1}^\infty$ of solutions of the following recurrence of boundary value problems
	
	
	
	\begin{equation}\label{poissonk}
		\begin{split}
			\Delta^Mu_{k,D}+ku_{k-1,D} & =  0,\,\, \text{on }\,\,D,\\
			u_{k,D}\lvert_{_{\partial D}} & = 0,
		\end{split}
	\end{equation}
	\noindent with $u_{0,D}=1 \,\,\text{on}\,\, D$.
	
	Let us note that $u_{1,D}=E_D^M$, i.e. the mean exit time function from $D$.
	
\end{definition}

Associated to the Poisson hierarchy of a domain $D \subseteq M$ it is defined the exit time moment spectrum of this domain in the following way:

\begin{definition}
	Let $D\subseteq M$ a smooth precompact domain.  We define the \emph{moment spectrum of $D$} as the sequence of integrals $\{\CA_k(D)\}_{k=1}^{\infty}$ given by:
	
	\begin{equation*}
		\CA_k(D):=\int_D u_{k,D}\,d\sigma\, ,
	\end{equation*}
	
	\noindent where $\{u_{k,D}\}_{k=1}^\infty$ is the Poisson hierarchy for $D$.
	
	Let us note that  $\CA_1(D)$ is the torsional rigidity of $D$.
\end{definition}

  With these definitions in hand, we have the following comparison theorem

 \begin{theorem}\label{mom1}
  Let $(M^n,g)$ be a complete noncompact Riemannian manifold, ($n \geq 2$), such that its isoperimetric profile function $I_M$ is lower semicontinuous. Let us suppose that $M$ admits a generalized isoperimetric inequality with respect $M_w$ in the sense that
$$
I_M({\rm vol}(B_t^w))\geq C \cdot {\rm vol}(S^w_t),
$$
Let $D \subseteq M$ an open and bounded domain, with smooth boundary $\partial D$.  Then 

 \begin{equation}\label{torsrig1}
	\CA_k(D) \leq \frac{1}{C^{2k}}\CA_k(B^{w}_{s(D)})\,\,\,\,\forall k
	\end{equation}
	
\noindent and hence, if $C=1$,

 \begin{equation}
	\lambda_1(D) \geq  \lambda_1(B^{w}_{s(D)})
	\end{equation}
	
	\noindent where $B^{w}_{s(D)}$ is the symmetrization of $D$ in $(M_w,g_w)$.
	\bigskip
	
	\end{theorem}
	\begin{proof}

Let us consider the Poisson hierarchies $\{ u_{k,D}\}_{k=1}^\infty$ on $D \subseteq M$ and $\{ \bar v_{k,s(D)}^{\omega}\}_{k=1}^\infty$ on $B^{\omega}_{s(D)}$.	

Namely, let us consider the problem, (k=1), 

\begin{equation}\label{prob1}
			\begin{cases}\Delta^M u +1 & =0,\,\text{ on }D,\\
			u\lvert_{_{\partial D}}  &= 0,\,\text{ on }\partial D,
		\end{cases}
	\end{equation}
	
	\noindent with solution $u_{1,D}$, and the problem
	
	\begin{equation}\label{prob2}
			\begin{cases}\Delta^M_{\omega} \bar v +1 & =0,\,\text{ on } B^{\omega}_{s(D)} ,\\
			\bar v\lvert_{_{S^{\omega}_{s(D)} }}  &= 0,\,\text{ on } \partial B^{\omega}_{s(D)} ,
		\end{cases}
	\end{equation}
	
	\noindent with solution $\bar v_{1,s(D)}^{\omega}$.

	Because $1^*=1$ on $B^{\omega}_{s(D)}$, the corresponding symmetrized problem in the model space, corresponds to the first problem \eqref{prob2} of the Poisson hierarchy. By applying our Theorem \ref{TeoConstant} 

\begin{equation}\label{recursion1}
	u_{1,D}^{*_{\omega}} \leq \frac{1}{C^2} v_{1,s(D)}^{\omega},
	\end{equation}
    
	From this point, we shall argue recursively in the following way: let us consider now the problem
	\begin{equation}\label{prob4}
			\begin{cases}\Delta^Mu+2 u_{1,D} & =0,\,\text{ on }D,\\
			u\lvert_{_{\partial D}}  &= 0,
		\end{cases}
	\end{equation}
	\noindent with solution $u_{2,s(D)}$.
	
The problem in the model space,
	
	\begin{equation}\label{prob5}
			\begin{cases}\Delta^M_{\omega} \bar v + 2\bar v_{1,s(D)}^{\omega} & =0,\,\text{ on } B^{\omega}_{s(D)} ,\\
			\bar v\lvert_{_{S^{\omega}_{s(D)} }}  &= 0,
		\end{cases}
	\end{equation}
	\noindent with solution $\bar v_{2,s(D)}^{\omega}$.
	
And the corresponding symmetrized problem  of the problem \eqref{prob4} is 

\begin{equation}\label{prob6}
		\begin{cases}
			\Delta^{M_{\omega}}v +2 u_{1,D}^{*_{\omega}} &=0,\,\,\text{on }B_{s(D)}^{\omega},\\
			v \lvert_{_{S_{s(D)}}^{\omega}}& = 0,
		\end{cases}
	\end{equation}
	\noindent with solution $v_{2,s(D)}^{\omega}$. We have, applying again Theorem \ref{TeoConstant}, that
	
	\begin{equation}\label{recursion2}
	u_{2,D}^{*_{\omega}} \leq \frac{1}{C^2} v_{2,s(D)}^{\omega}
	\end{equation}
	
	\noindent But, on the other hand, as 
	\begin{equation*}
	u_{1,D}^{*_{\omega}} \leq \frac{1}{C^2}\bar v_{1,s(D)}^{\omega}
	\end{equation*}
	
	\noindent then
	
	\begin{equation*}
	-\frac{1}{2} \Delta^{M_{\omega}}v_{2,s(D)}^{\omega} \leq \frac{1}{C^2}\bar v_{1,s(D)}^{\omega}=-\frac{1}{2} \Delta^{M_{\omega}}\frac{1}{C^2} \bar v_{2,s(D)}^{\omega}
	\end{equation*}
	
	Hence, 
	$$\Delta^{M_{\omega}}\bigg(v_{2,s(D)}^{\omega}-\frac{1}{C^2} \bar v_{2,s(D)}^{\omega}\bigg) \geq 0$$
	\noindent  and, as $v_{2,s(D)}^{\omega}=\bar v_{2,s(D)}^{\omega}=0 \,\,\,\text{on}\,\,\, S_{s(D)}^{\omega}$, 
	$$v_{2,s(D)}^{\omega}-\frac{1}{C^2} \bar v_{2,s(D)}^{\omega}=0 \,\,\,\text{on}\,\,\, S_{s(D)}^{\omega}$$
	\noindent so, applying the Maximum Principle,
	$$v_{2,s(D)}^{\omega} \leq \frac{1}{C^2} \bar v_{2,s(D)}^{\omega}$$
	\noindent and therefore
	\begin{equation}\label{recursion3}
	u_{2,D}^{*_{\omega}} \leq \frac{1}{C^2} v_{2,s(D)}^{\omega} \leq \frac{1}{C^4} \bar v_{2,s(D)}^{\omega}
	\end{equation}	
	\noindent and, recursively,
	
	\begin{equation}\label{tower1}
	u_{k,D}^{*_{\omega}} \leq \frac{1}{C^{2k}}  \bar v_{k,s(D)}^{\omega}\,\,\forall k=2,...
	\end{equation}
	\noindent and hence, for all $k=1,...$,
	
	\begin{equation}\label{tower2}
	\begin{aligned}
	\CA_k(D)&=\int_D u_{k,D} d\sigma \leq \int_{B_{s(D)}^{\omega}}u_{k,D}^{*_{\omega}}d\bar \sigma  \\& 
	\leq  \int_{B_{s(D)}^{\omega}}  \frac{1}{C ^{2k}}\bar v_{k, s(D)}^{\omega} =\frac{1}{C^{2k}} \CA_k(B_{s(D)}^{\omega})
	\end{aligned}
	\end{equation}	

To prove, assuming that $C=1$, that
\item \begin{equation}
	\lambda_1(D) \geq \lambda_1(B^{w_0}_{s(D)})
	\end{equation}
	\noindent we use the following expression for the first Dirichlet eigenvalue of a domain, (see \cite{McMe}):
\begin{equation*}
\lambda_1(D)= \sup \left\{\eta \geq 0 \,:\, \lim_{k \to \infty}
\sup
\left(\frac{\eta}{2}\right)^k\frac{\mathcal{A}_{k}(D)}{\Gamma(k+1)}
<\infty\right\} \quad .
\end{equation*}

Hence, as $\CA_k(D) \leq  \CA_k(B_{s(D)}^{\omega})\,\,\forall k$, then
\begin{equation*}
\begin{aligned} 
\mathcal{F}_2:&=\{\eta \geq 0 \,:\, \lim_{k \to \infty}  \sup \left(\frac{\eta}{2}\right)^k\frac{\mathcal{A}_{k}(B^{\omega}_{s(D)})}{\Gamma(k+1)} <\infty\}\\
	&\subseteq \mathcal{F}_1:= \{\eta \geq 0 \,:\, \lim_{k \to \infty} \sup \left(\frac{\eta}{2}\right)^k\frac{\mathcal{A}_{k}(D)}{\Gamma(k+1)} <\infty\}
	\end{aligned}
	\end{equation*}
	
	 so we have, 

\begin{equation*}\label{meyer2}
\begin{aligned}
\lambda_1(D) & = \sup \mathcal{F}_1 \geq
\sup \mathcal{F}_2 =
\sup \{\eta \geq 0 \,:\, \lim_{k \to \infty} \sup \left(\frac{\eta}{2}\right)^k\frac{\mathcal{A}_{k}(B^{\omega}_{s(D)})}{\Gamma(k+1)} <\infty\}\\
& =
 \lambda_1(B^{\omega}_{s(D)}).
\end{aligned}
\end{equation*}
	\end{proof}

We follow the same procedure to obtain 
 \begin{theorem}\label{mom2}
  Let $(M^n,g)$ be a complete noncompact Riemannian manifold, ($n \geq 2$), such that its isoperimetric profile function $I_M$ is lower semicontinuous and such that $\I_n(M)>0$. Let $D \subseteq M$ an open and bounded domain, with smooth boundary $\partial D$.  Then 

 \begin{equation}\label{torsrig1.1}
	\CA_k(D) \leq \bigg(\frac{\I_n(\erre^n)}{\I_n(M)}\bigg)^{2k}\CA_k(B^{w_0}_{s(D)})\,\,\,\,\forall k
	\end{equation}
\noindent and if $\I_n(M) = \I_n(\erre^n)$, then $ \CA_k \leq \CA_k(B^{w_0}_{s(D)})\,\,\forall k$ and

 \begin{equation}
	\lambda_1(D) \geq \lambda_1(B^{w_0}_{s(D)})
	\end{equation}
	
	\noindent where $B^{w_{0}}_{s(D)}$ is the symmetrization of $D$ in $(\erre^n, g_{w_{0}})$.
	\bigskip
	
	\end{theorem}
	\begin{proof}
	The proof follows the same steps than the proof of Theorem \ref{mom1}, but now we apply Theorem \ref{talenti2}.
	\end{proof}


\end{document}